\documentclass[11pt,a4paper]{amsart}
\usepackage[T1]{fontenc}
\usepackage[utf8]{inputenc}
\usepackage{lmodern,microtype}
\usepackage{amssymb,mathtools,enumitem}
\usepackage[margin=2.5cm]{geometry}
\usepackage[hidelinks]{hyperref}

\newtheorem{theorem}{Theorem}[section]
\newtheorem{proposition}[theorem]{Proposition}
\newtheorem{lemma}[theorem]{Lemma}
\newtheorem{corollary}[theorem]{Corollary}
\theoremstyle{remark}
\newtheorem{remark}[theorem]{Remark}
\numberwithin{equation}{section}
\setlist[enumerate,1]{label=\textup{(\roman*)},leftmargin=2.4em}

\newcommand{\R}{\mathbb R}
\newcommand{\Sp}{\mathbb S}
\newcommand{\cH}{\mathcal H}
\newcommand{\cV}{\mathcal V}
\newcommand{\cA}{\mathcal A}
\newcommand{\cB}{\mathcal B}
\newcommand{\cE}{\mathcal E}
\newcommand{\cP}{\mathcal P}
\newcommand{\cL}{\mathcal L}
\newcommand{\cX}{\mathcal X}
\newcommand{\cN}{\mathcal N}
\newcommand{\cK}{\mathcal K}
\newcommand{\cM}{\mathcal M}
\newcommand{\cR}{\mathcal R}
\newcommand{\DN}{\mathcal D}
\newcommand{\vr}{\varrho}
\newcommand{\dn}{\partial_\nu}
\newcommand{\eps}{\varepsilon}
\newcommand{\norm}[1]{\lVert #1\rVert}
\newcommand{\abs}[1]{\lvert #1\rvert}
\newcommand{\ip}[2]{\langle #1,#2\rangle}
\newcommand{\hnorm}[1]{\norm{#1}_{1/2}}
\newcommand{\Sch}{\mathfrak S}
\newcommand{\II}{\mathrm{II}}
\newcommand{\lm}[1]{\lambda^{(m)}_{#1}}
\DeclareMathOperator{\dv}{div}
\DeclareMathOperator{\Ric}{Ric}
\DeclareMathOperator{\Imag}{Im}
\DeclareMathOperator{\sgn}{sgn}

\title[Local extensions and higher order Steklov problems]{Local extensions of the Dirichlet-to-Neumann map and Weyl's law for higher order Steklov problems}

\author[J. Fern\'andez Bonder]{Juli\'an Fern\'andez Bonder}
\address{Departamento de Matem\'atica, Facultad de Ciencias Exactas y Naturales, Universidad de Buenos Aires, Buenos Aires, Argentina, and Instituto de C\'alculo UBA-CONICET, Buenos Aires, Argentina}
\email{jfbonder@dm.uba.ar}

\author[J. P. Pinasco]{Juan Pablo Pinasco}
\address{Departamento de Matem\'atica, Facultad de Ciencias Exactas y Naturales, Universidad de Buenos Aires, Buenos Aires, Argentina, and IMAS, UBA-CONICET, Buenos Aires, Argentina}
\email{jpinasco@dm.uba.ar}

\author[A. Salort]{Ariel Salort}
\address{Departamento de Matem\'aticas Aplicadas y Ciencia de Datos, Universidad San Pablo-CEU, CEU Universities, Juli\'an Romea 2, 28003 Madrid, Spain}
\email{ariel.salort@ceu.es}

\date{December 28, 2026}

\begin{document}

\begin{abstract}
In this work we study higher order Steklov eigenvalue problems in bounded domains of a Riemannian manifold. We show that the $k$-th eigenvalue $\lambda_k$ of the biharmonic Steklov problem and the $k$-th eigenvalue $\eta_k$ of the classical one, with the same weight, bounded below by a positive constant, satisfy $\lambda_k=2\eta_k+O(\log^{1/2}(2+\eta_k))$ when the boundary is of class $C^{1,1}$ and the metric is Lipschitz. As an application, we obtain Weyl's law for $\lambda_k$ under these hypotheses. We then extend these results to the operators $\Delta^m$, where the factor is $m$ and the error is bounded for smooth metrics and $C^{1,1}$ boundaries. The proof uses a single explicit test function, a power of a defining function times the harmonic extension of the datum, that is optimal up to terms of order $-1$. We also obtain the corresponding comparison, with factor $1/(1-s)$, for the weights that appear in the extension problem of Caffarelli and Silvestre for the fractional Laplacian, together with Weyl's law. Finally, for smooth data we compute the next term in the comparison, that depends on the curvature of the boundary.
\end{abstract}

\maketitle

\section{Introduction}

In this work we study eigenvalue problems for higher order elliptic operators in which the spectral parameter appears in the boundary condition. The most classical problem of this type is the one introduced by Steklov at the beginning of the last century,
\begin{equation}\label{hs}
\begin{cases}\Delta W=0&\text{in }\Omega,\\ \dn W+\eta\vr W=0&\text{on }\Gamma,\end{cases}
\end{equation}
where $\Omega$ is a bounded domain with boundary $\Gamma=\partial\Omega$, $\nu$ is the \emph{inward} unit normal and $\vr\ge0$ is a weight. It is well known that, under appropriate hypotheses on $\Gamma$ and $\vr$, this problem has a sequence of eigenvalues $0=\eta_1<\eta_2\le\dots\to\infty$, and that these are the eigenvalues of the Dirichlet-to-Neumann operator of $\Omega$ with respect to the weight $\vr$.

The fourth order problem that motivated this article is the biharmonic Steklov problem
\begin{equation}\label{bs}
\begin{cases}\Delta^2u=0&\text{in }\Omega,\\ u=0&\text{on }\Gamma,\\ \Delta u+\lambda\vr\,\dn u=0&\text{on }\Gamma,\end{cases}
\end{equation}
that goes back at least to the work of Kuttler and Sigillito \cite{KS}. This problem appears in the study of the supported plate and, by means of the duality principle of Fichera \cite{Fi}, in a priori estimates for harmonic functions. We refer to \cite{FGW,BFG} for more details and further references, and to \cite{LP2} for its relation with the spaces of traces in Lipschitz domains. Again, there is a sequence of eigenvalues $0<\lambda_1\le\lambda_2\le\dots\to\infty$, and we are interested in its asymptotic behavior.

For problem \eqref{hs} the asymptotic behavior of the eigenvalues is well understood. Weyl's law was proved by Sandgren \cite{Sa} for $C^2$ boundaries. It was extended by Agranovich \cite{Ag} to Lipschitz boundaries that are of class $C^1$ outside a closed set of measure zero and, more recently, to general Lipschitz boundaries, see \cite{KLP} for $n=2$ and \cite{Ro}. For problem \eqref{bs}, if all the data are smooth, Weyl's law is a particular case of the general theorems of Kozhevnikov \cite{Ko} and of Birman and Solomyak \cite{BS82}. See also \cite{Liu12} for a different approach, based on the symbol of the associated pseudodifferential operator. When the data have only finite smoothness, much less is known. For boundaries and metrics of class $C^2$ and bounded weights, the result was stated by Liu in \cite{Liu11}. The proof there relies on the Dirichlet--Neumann bracketing method, that consists in dividing a neighborhood of $\Gamma$ into small cells and comparing the eigenvalues in $\Omega$ with the ones in the cells. However, some of the arguments in that proof are not correct. In fact, in contrast with the second order case, every harmonic function has zero energy for the functional $\int\abs{\Delta u}^2$. So, when no condition is imposed on the lateral walls of the cells, the energy does not control the normal derivative on $\Gamma$, and the counting function that should give the upper bound is infinite. We discuss this in detail in Appendix~\ref{sec:liu}.

The main contribution of this article is a direct comparison between problems \eqref{bs} and \eqref{hs}, that avoids the bracketing method and that is valid for domains and metrics of low regularity. As we will see, this comparison is not a peculiarity of the bilaplacian. It also holds for the powers $\Delta^m$ and for the degenerate operators that appear in the extension problem of Caffarelli and Silvestre \cite{CS}.

In order to state our results we need to introduce some notation. Let $M$ be a smooth manifold of dimension $n\ge2$ with a Riemannian metric $g$, and let $\Omega\subset M$ be a connected, relatively compact open set with nonempty boundary $\Gamma$. We denote by $\Delta$ the Laplace--Beltrami operator, by $ds$ the surface measure on $\Gamma$ and by $\norm\cdot$ the $L^2$ norm, in $\Omega$ or on $\Gamma$. Given $w\in H^{1/2}(\Gamma)$, we denote by $Pw\in H^1(\Omega)$ its harmonic extension and we define
\begin{equation}\label{q}
\begin{gathered}
\DN(w):=\int_\Omega\abs{\nabla Pw}^2,\qquad \hnorm w^2:=\DN(w)+\norm w^2,\\
q(w):=\min\Bigl\{\int_\Omega\abs{\Delta u}^2:\ u\in H^2(\Omega)\cap H^1_0(\Omega),\ \dn u=w\Bigr\}.
\end{gathered}
\end{equation}
We use the same letter $\DN$ for the Dirichlet-to-Neumann operator, that is, the self-adjoint operator in $L^2(\Gamma)$ associated to this form. Observe that $\eta_k$ and $\lambda_k$ are the min--max values of the quotients
\[
\frac{\DN(w)}{\int_\Gamma\vr w^2\,ds}\qquad\text{and}\qquad\frac{q(w)}{\int_\Gamma\vr w^2\,ds},
\]
respectively. Therefore, in order to compare the eigenvalues it is enough to compare the quadratic forms $q$ and $\DN$, that are defined in the same space $H^{1/2}(\Gamma)$. The error in this comparison will be expressed in terms of
\begin{equation}\label{ell}
\ell(w):=\log\Bigl(2+\frac{\hnorm w^2}{\norm w^2}\Bigr),\qquad w\in H^{1/2}(\Gamma),\ w\ne0 .
\end{equation}

We will consider two sets of hypotheses on the data:
\begin{equation}\tag{A}\label{A}
\text{$g$ is Lipschitz continuous and $\Gamma$ is of class $C^{1,1}$;}
\end{equation}
\begin{equation}\tag{A$^+$}\label{Aplus}
\text{$g$ is of class $C^{1,1}$ and $\Gamma$ is of class $C^{2,1}$.}
\end{equation}

Our first result reads as follows.

\begin{theorem}\label{t:main}
Assume \eqref{A}. Then there exists a constant $C>0$, depending only on $\Omega$ and $g$, such that
\begin{equation}\label{main}
\abs{\,q(w)-2\DN(w)}\le C\,\norm w^2\,\ell(w)^{1/2}\qquad\text{for every }w\in H^{1/2}(\Gamma),\ w\ne0 .
\end{equation}
Moreover, if $\vr\in L^p(\Gamma)$ for some $p>n-1$ and $\vr\ge\vr_0>0$, then
\[
\abs{\lambda_k-2\eta_k}\le C\log^{1/2}(2+\eta_k)\qquad\text{for every }k\ge1,
\]
where $C$ depends only on $\Omega$, $g$ and $\vr_0$. If \eqref{Aplus} holds, the right-hand sides can be replaced by $C\norm w^2$ and by $C$, respectively.
\end{theorem}

In the unit ball of $\R^n$ with $\vr=1$ the eigenvalues are explicit. In fact, in the space of spherical harmonics of degree $k$ one has $\eta=k$ and $\lambda=2k+n$, see \cite{FGW}. So the bound $O(1)$ under \eqref{Aplus} cannot be improved to $o(1)$. For the ball, the relation between the two sequences was already observed in \cite[Remark~6.5]{Liu11}. For smooth data the principal symbols of the operators associated to \eqref{bs} and \eqref{hs} are $2\abs\xi/\vr$ and $\abs\xi/\vr$, and the comparison of the eigenvalues can be deduced from the symbolic calculus. The main novelty here is that Theorem~\ref{t:main} holds for $C^{1,1}$ domains and Lipschitz metrics, where these tools are not available. As far as we know, this comparison was not stated before for general domains. Let us mention that the comparison between $\eta_k$ and the square roots of the eigenvalues of the Laplacian of $\Gamma$ was obtained by Provenzano and Stubbe in \cite{PS}, see also \cite{Xi}.

Notice that \eqref{main} does not depend on $\vr$, and so it can also be applied to weights that vanish on a part of $\Gamma$. As an application, we obtain Weyl's law for problem \eqref{bs}. We denote by $\omega_{n-1}$ the volume of the unit ball of $\R^{n-1}$.

\begin{corollary}\label{c:weyl}
Assume \eqref{A} and let $\vr\in L^p(\Gamma)$, $p>n-1$, be such that $\vr\ge0$ and $\vr\not\equiv0$. Then
\begin{equation}\label{weyl}
\lim_{\tau\to\infty}\frac{\#\{k:\lambda_k\le\tau\}}{\tau^{n-1}}=\frac{\omega_{n-1}}{(4\pi)^{n-1}}\int_\Gamma\vr^{\,n-1}\,ds .
\end{equation}
\end{corollary}

In particular, this gives a proof of the result stated in \cite{Liu11} for $C^2$ data and bounded weights, under weaker assumptions on the boundary, the metric and the weight.

In order to understand where the factor $2$ comes from, it is convenient to look at the half-space $\R^n_+=\{(x,t):x\in\R^{n-1},\ t>0\}$. In this case, if $W$ is the harmonic extension of $w$, then the minimum in the definition of $q$ is attained at $u=tW$, and a direct computation gives
\begin{equation}\label{half2}
\int_{\R^n_+}\abs{\Delta u}^2=2\int_{\R^n_+}\abs{\nabla W}^2=2\,\ip{(-\Delta)^{1/2}w}w .
\end{equation}
That is, the harmonic and the biharmonic extensions give the same operator on the boundary, up to the factor $2$. This is a particular case of two more general facts.

The first one concerns the powers of the Laplacian. We denote $D^m=\Delta^{m/2}$ if $m$ is even and $D^m=\nabla\Delta^{(m-1)/2}$ if $m$ is odd. Then, among the functions that satisfy $u=\partial_tu=\dots=\partial_t^{m-2}u=0$ and $\partial_t^{m-1}u=w$ on $\{t=0\}$, the minimum of $\int\abs{D^mu}^2$ is attained at
\begin{equation}\label{halfm}
u=\frac{t^{m-1}}{(m-1)!}\,W,\qquad\text{and its value is}\qquad m\int_{\R^n_+}\abs{\nabla W}^2 .
\end{equation}

The second one is related to the fractional Laplacian. Given $0<s<1$, let $a=1-2s$ and let $W$ be the solution of
\begin{equation}\label{cs}
\begin{cases}\dv(t^a\nabla W)=0&\text{in }\R^n_+,\\ W=w&\text{on }\{t=0\}.\end{cases}
\end{equation}
In the celebrated paper \cite{CS}, Caffarelli and Silvestre proved that $-\lim_{t\to0}t^a\partial_tW=d_s(-\Delta)^sw$, and hence
\begin{equation}\label{ds}
\int_{\R^n_+}t^a\abs{\nabla W}^2=d_s\,\ip{(-\Delta)^sw}w,\qquad d_s=2^{1-2s}\,\frac{\Gamma(1-s)}{\Gamma(s)} ,
\end{equation}
where in the last formula $\Gamma(\cdot)$ is Euler's Gamma function, and not the boundary of $\Omega$.
Now, among the functions that vanish on $\{t=0\}$ and satisfy $t^{-a}\partial_tu\to w$ as $t\to0$, the minimum of $\int t^a\abs{\dv(t^{-a}\nabla u)}^2$ (see Proposition~\ref{p:half} for the precise statement) is attained at
\begin{equation}\label{halfs}
u=\frac{t^{2-2s}}{2-2s}\,W,\qquad\text{and its value is}\qquad\frac1{1-s}\int_{\R^n_+}t^a\abs{\nabla W}^2 .
\end{equation}

Observe that \eqref{half2} is the case $m=2$ of \eqref{halfm} and the case $s=\frac12$ of \eqref{halfs}. Both are particular cases of a formula for every $m$ and every $s$, with an explicit factor $c_m(s)$ such that $c_m(\frac12)=m$ and $c_2(s)=\frac1{1-s}$ (Proposition~\ref{p:cms}). These identities are not new. Higher order extensions for the fractional Laplacian were introduced by Yang \cite{Ya}, and the energies above are contained in the work of Case \cite{Ca2}, where powers of weighted Laplacians in the half-space are considered. In the context of conformal geometry, extension problems on manifolds and their boundary operators were studied by Chang and Gonz\'alez \cite{CG} and by Case \cite{Ca1}.

In a bounded domain these identities are no longer true, since the half-space is flat and invariant under dilations and $\Omega$ is not. Our next results show that they remain true up to terms of lower order. From now on, we assume that the metric $g$ is smooth.

We begin with the powers of the Laplacian. For $m\ge1$, let $V_m=H^m(\Omega)\cap H^{m-1}_0(\Omega)$. We consider the problem of finding $\lambda$ and $u\in V_m$, $u\ne0$, such that
\begin{equation}\label{prob}
\int_\Omega D^mu\cdot D^m\varphi=\lambda\int_\Gamma\vr\,\dn^{m-1}u\,\dn^{m-1}\varphi\,ds\qquad\text{for every }\varphi\in V_m .
\end{equation}
This is the weak formulation of the equation $\Delta^mu=0$ in $\Omega$ with the boundary conditions $u=\dn u=\dots=\dn^{m-2}u=0$ and
\[
\begin{cases}\Delta^{m/2}u+\lambda\vr\,\dn^{m-1}u=0&\text{if $m$ is even,}\\ \dn\Delta^{(m-1)/2}u+\lambda\vr\,\dn^{m-1}u=0&\text{if $m$ is odd.}\end{cases}
\]
So for $m=1$ and $m=2$ we recover problems \eqref{hs} and \eqref{bs}. We denote by $\lm k$ the eigenvalues of \eqref{prob} and we define
\begin{equation}\label{qm}
q_m(w):=\min\Bigl\{\int_\Omega\abs{D^mu}^2:\ u\in V_m,\ \dn^{m-1}u=w\Bigr\},\qquad w\in H^{1/2}(\Gamma).
\end{equation}

\begin{theorem}\label{t:poli}
Let $g$ be smooth, let $\Gamma$ be of class $C^{1,1}$ and let $m\ge2$. Then there exists a constant $C>0$, depending only on $\Omega$, $g$ and $m$, such that
\begin{equation}\label{poli}
\abs{\,q_m(w)-m\,\DN(w)}\le C\,\norm w^2\qquad\text{for every }w\in H^{1/2}(\Gamma).
\end{equation}
As a consequence, if $\vr\in L^p(\Gamma)$ for some $p>n-1$, we have:
\begin{enumerate}
\item if $\vr\ge\vr_0>0$, then $\abs{\lm k-m\,\eta_k}\le C$ for every $k\ge1$, where $C$ depends only on $\Omega$, $g$, $m$ and $\vr_0$;
\item if $\vr\ge0$ and $\vr\not\equiv0$, then $\displaystyle\lim_{\tau\to\infty}\frac{\#\{k:\lm k\le\tau\}}{\tau^{n-1}}=\frac{\omega_{n-1}}{(2\pi m)^{n-1}}\int_\Gamma\vr^{\,n-1}\,ds$.
\end{enumerate}
\end{theorem}

The test function that gives Theorem~\ref{t:poli} is the one suggested by \eqref{halfm},
\begin{equation}\label{comp}
u=\frac{\sigma^{m-1}}{(m-1)!}\,Pw ,
\end{equation}
where $\sigma$ is a suitable function that behaves like the distance to $\Gamma$. It is much better than the theorem requires.

\begin{proposition}\label{p:near}
Under the hypotheses of Theorem~\ref{t:poli}, let $u$ be given by \eqref{comp}, with $\sigma$ as in Lemma~\ref{l:sigma}. Then $u\in V_m$, $\dn^{m-1}u=w$, and
\[
0\le\int_\Omega\abs{D^mu}^2-q_m(w)\le C\int_\Omega\abs{Pw}^2 .
\]
\end{proposition}

If the boundary is smooth, the right-hand side is equivalent to the square of the norm of $w$ in $H^{-1/2}(\Gamma)$. So \eqref{comp} determines $q_m$ up to operators of order $-1$, and not only up to operators of order $0$. In particular, it contains the second term of the comparison, see Remark~\ref{r:direct}.

Other Steklov problems for the polyharmonic operator were considered in the literature. In \cite{Li} the parameter appears in all the boundary conditions. In \cite{LP} it is attached to only one of the normal derivatives, but the other ones are not required to vanish and they appear in the quadratic form. For smooth data and $\vr>0$, the main term in (ii) can also be obtained from the general theorem of Kozhevnikov \cite[\S4, Theorem~2]{Ko}. We are not aware of previous results for \eqref{prob} in the spirit of Theorem~\ref{t:poli}.

For $m=2$ and smooth metrics, Theorem~\ref{t:poli} improves Theorem~\ref{t:main}, since the error is bounded even if $\Gamma$ is only of class $C^{1,1}$. We assume that $g$ is smooth just for simplicity. However, some regularity is needed, as the following remark shows.

\begin{remark}\label{r:metric}
Let $\Gamma$ be of class $C^{1,1}$. For $m\ge3$, Theorem~\ref{t:poli} holds if $g$ is of class $C^{m-2,1}$. For $m=2$, it holds if $g$ is of class $C^{1,\alpha}$ for some $\alpha>0$, but it is not true for every metric of class $C^1$. In particular, the bounds $C\norm w^2$ and $C$ in Theorem~\ref{t:main} hold under a weaker hypothesis than \eqref{Aplus}. However, the proof is more involved, while under \eqref{Aplus} it is enough to integrate by parts once. On the other hand, there are Lipschitz metrics for which the power $\frac12$ of $\ell(w)$ in \eqref{main} is optimal. These statements are proved in Appendix~\ref{sec:finite}. Let us stress that these examples are for the quadratic forms. We do not know if $\lambda_k-2\eta_k$ is bounded for every Lipschitz metric.
\end{remark}

Next, we consider the weights of Caffarelli and Silvestre. Assume that $\Gamma$ is smooth and let $\sigma\in C^\infty(\overline\Omega)$ be such that $\sigma>0$ in $\Omega$, and $\sigma=0$ and $\nabla\sigma=\nu$ on $\Gamma$. Let $0<s<1$ and $a=1-2s$. Given $w\in H^s(\Gamma)$, let $W$ be the solution of $\dv(\sigma^a\nabla W)=0$ in $\Omega$ with $W=w$ on $\Gamma$. We define
\begin{align}
\DN_s(w)&:=\int_\Omega\sigma^a\abs{\nabla W}^2,\label{Ds}\\
q_s(w)&:=\min\Bigl\{\int_\Omega\sigma^a\bigl(\dv(\sigma^{-a}\nabla u)\bigr)^2:\ u=0,\ \sigma^{-a}\dn u=w\ \text{ on }\Gamma\Bigr\},\label{qs}
\end{align}
where the boundary conditions are understood in the sense of Section~\ref{sec:cs}. For $s=\frac12$ we recover $\DN$ and $q$. We denote by $\eta_{s,k}$ and $\lambda_{s,k}$ the min--max values of $\DN_s(w)/\int_\Gamma\vr w^2$ and $q_s(w)/\int_\Gamma\vr w^2$. These are the eigenvalues of the problems
\[
\begin{cases}\dv(\sigma^a\nabla W)=0&\text{in }\Omega,\\ \sigma^a\dn W+\eta\vr W=0&\text{on }\Gamma,\end{cases}
\qquad\text{and}\qquad
\begin{cases}L^2u=0&\text{in }\Omega,\\ u=0&\text{on }\Gamma,\\ Lu+\lambda\vr\,\sigma^{-a}\dn u=0&\text{on }\Gamma,\end{cases}
\]
where $Lu:=\sigma^a\dv(\sigma^{-a}\nabla u)$.

\begin{theorem}\label{t:cs}
Let $g$ and $\Gamma$ be smooth and let $0<s<1$. Then there exists a constant $C>0$, depending only on $\Omega$, $g$, $\sigma$ and $s$, such that
\begin{equation}\label{csq}
\Bigl|\,q_s(w)-\frac1{1-s}\,\DN_s(w)\Bigr|\le C\,\norm w\,\bigl(\DN_s(w)^{1/2}+\norm w\bigr)\qquad\text{for every }w\in H^s(\Gamma).
\end{equation}
In particular, if $\vr\in L^p(\Gamma)$ for some $p\ge1$ with $p>\frac{n-1}{2s}$, and $\vr\ge\vr_0>0$, then
\[
\lambda_{s,k}=\frac{\eta_{s,k}}{1-s}+O\bigl(1+\sqrt{\eta_{s,k}}\,\bigr),
\]
with a constant that depends only on $\Omega$, $g$, $\sigma$, $s$ and $\vr_0$.
\end{theorem}

In order to obtain Weyl's law in this case, we also compare $\DN_s$ with the fractional powers of the Laplacian $\Delta_\Gamma$ of $\Gamma$, with the constant $d_s$ given by \eqref{ds}.

\begin{theorem}\label{t:csw}
Under the hypotheses of Theorem~\ref{t:cs}, for every $w\in H^s(\Gamma)$ we have
\begin{equation}\label{csL}
\bigl|\,\DN_s(w)-d_s\,\ip{(-\Delta_\Gamma)^sw}w\bigr|\le C\,\norm w\,\bigl(\DN_s(w)^{1/2}+\norm w\bigr).
\end{equation}
As a consequence, if $\vr\in L^p(\Gamma)$ for some $p\ge1$ with $p>\frac{n-1}{2s}$, $\vr\ge0$ and $\vr\not\equiv0$, then
\begin{equation}\label{csweyl}
\lim_{\tau\to\infty}\frac{\#\{k:\lambda_{s,k}\le\tau\}}{\tau^{\frac{n-1}{2s}}}=\frac{\omega_{n-1}}{(2\pi)^{n-1}}\Bigl(\frac{1-s}{d_s}\Bigr)^{\frac{n-1}{2s}}\int_\Gamma\vr^{\frac{n-1}{2s}}\,ds,
\end{equation}
and the same is true for the eigenvalues $\eta_{s,k}$, with $\frac1{d_s}$ in place of $\frac{1-s}{d_s}$.
\end{theorem}

For $s=\frac12$ we have $d_s=1$, and \eqref{csweyl} is \eqref{weyl}.

Finally, for smooth data we are able to compute the next term in the comparison between $q_m$ and $\DN$. This term depends on the curvature of $\Gamma$. We denote by $\II$ the second fundamental form of $\Gamma$, with the sign for which it is positive in the case of the ball, by $H$ its trace, and $\hat\xi=\xi/\abs\xi$.

\begin{theorem}\label{t:second}
Let $g$ and $\Gamma$ be smooth and let $m\ge1$.
\begin{enumerate}
\item Modulo pseudodifferential operators of order $-1$,
\begin{equation}\label{symbol}
q_m=m\,\DN+\Bigl\lfloor\frac m2\Bigr\rfloor H+\frac{m(m-1)}2\,\II(\hat\xi,\hat\xi).
\end{equation}
\item Let $\Omega$ be a domain in a surface with Gauss curvature $K$, with connected boundary and Euler characteristic $\chi(\Omega)$, and let $\vr>0$ be smooth. Then
\begin{equation}\label{surf}
\lm k-m\,\eta_k\to\Bigl\lfloor\frac{m^2}2\Bigr\rfloor\,\frac{2\pi\chi(\Omega)-\int_\Omega K}{\int_\Gamma\vr\,ds}\qquad\text{as }k\to\infty .
\end{equation}
\item Let $\Omega\subset\R^2$ be a bounded domain with Euler characteristic $\chi(\Omega)$, let $\vr>0$ be smooth and let $m$ be even. Then
\begin{equation}\label{plane}
\lm k-m\,\eta_{k+m\chi(\Omega)}\to0\qquad\text{as }k\to\infty .
\end{equation}
\end{enumerate}
\end{theorem}

For instance, if $\Omega\subset\R^2$ is simply connected, \eqref{surf} gives
\begin{equation}\label{simply}
\lm k-m\,\eta_k\to\Bigl\lfloor\frac{m^2}2\Bigr\rfloor\,\frac{2\pi}{\int_\Gamma\vr\,ds}\qquad\text{for every }m,
\end{equation}
and for $m=2$ \eqref{plane} says that for large $k$ the eigenvalues of \eqref{bs} are close to twice the eigenvalues of \eqref{hs}, once the first two of them are removed. It is worth noticing that this does not depend on the shape of $\Omega$ or on the distribution of the weight: only the total mass $\int_\Gamma\vr\,ds$ appears in \eqref{simply}. When $\Omega$ is an annulus, $\chi(\Omega)=0$ and there is no shift. Observe also that the curvature of $g$ in the interior of $\Omega$ does not appear in \eqref{symbol}. In dimension two, it appears in \eqref{surf} as a consequence of the Gauss--Bonnet theorem.

Let us now describe the ideas in the proofs. In view of the half-space case, it is natural to consider the function $u=\sigma Pw$, where $\sigma$ is a function that behaves like the distance to $\Gamma$. Since $Pw$ is harmonic, we have $\Delta u=2\nabla\sigma\cdot\nabla Pw+Pw\,\Delta\sigma$. Then, by means of a Pohozaev type identity, we obtain that the energy of $u$ is $2\DN(w)$ up to an error of lower order. The logarithm in \eqref{main} comes from the term $\int_\Omega\Delta\sigma\,Pw\,\nabla\sigma\cdot\nabla Pw$, that we estimate using the $L^2$ norm of $Pw$ on the level sets of $\sigma$. This gives the upper bound for $q(w)$. For the lower bound, observe that any other admissible function is of the form $u-\varphi$ with $\varphi\in H^2_0(\Omega)$. Therefore, by orthogonality,
\begin{equation}\label{orto}
0\le\int_\Omega\abs{\Delta u}^2-q(w)=\sup_{0\ne\varphi\in H^2_0(\Omega)}\frac{\bigl(\int_\Omega\Delta u\,\Delta\varphi\bigr)^2}{\int_\Omega\abs{\Delta\varphi}^2},
\end{equation}
and it is enough to show that the right-hand side is bounded by $C\norm w^2$, which follows from Hardy's inequality. We want to point out that we work in the whole domain $\Omega$ and we do not need to divide it into cells. This is the reason why the difficulties of the bracketing method do not appear.

The proofs of Theorems~\ref{t:poli} and~\ref{t:cs} follow the same lines, with the functions given by \eqref{halfm} and \eqref{halfs}. However, some technical difficulties appear. For the powers of the Laplacian, one needs to control higher order derivatives of $\sigma$, that is not smooth up to the boundary when $\Gamma$ is only of class $C^{1,1}$. Moreover, $D^mu$ contains a term $h\,Pw$ with $h$ bounded and not small near $\Gamma$. If we only use that $h$ is bounded, its product with the principal part of $D^mu$ gives again a logarithm. With an integration by parts (Lemma~\ref{l:cross}) we only need to control $\sigma\abs{\nabla h}^2\abs{Pw}^2$, and this is a Carleson measure estimate. In this way no correction term has to be added to the test function \eqref{comp}. The factor $m$ comes from a recurrence for some integrals of the derivatives of $Pw$ and a binomial identity. For the weights, a weighted version of Hardy's inequality is needed. The comparison \eqref{csL} is simpler. Since the problem is of second order, it is enough to multiply by a cut-off function and to compare $\Omega$ with the cylinder $\Gamma\times(0,\infty)$.

The argument for $m=2$ is short and elementary, and it also has an interior formulation that does not involve traces or Sobolev spaces, see Appendix~\ref{sec:interior}.

The paper is organized as follows: in Section~\ref{sec:half} we analyze the case of the half-space. In Section~\ref{sec:two} we prove Theorem~\ref{t:main}, and in Section~\ref{sec:weyl} we deduce Weyl's law. Section~\ref{sec:poli} is devoted to the operators $\Delta^m$ and Section~\ref{sec:cs} to the weights of Caffarelli and Silvestre. In Section~\ref{sec:second} we prove Theorem~\ref{t:second} and we mention some open questions. Finally, in Appendix~\ref{sec:liu} we discuss the proof given in \cite{Liu11}, in Appendix~\ref{sec:finite} we prove the statements of Remark~\ref{r:metric}, and in Appendix~\ref{sec:interior} we give the interior statement for the bilaplacian.

\section{The half-space}\label{sec:half}

In this section we prove the identities \eqref{halfm} and \eqref{halfs}, and the general formula that contains them. Although these results are known, see \cite{Ya,Ca2}, we include the proofs since they are very simple and they show, in a case where there are no errors, the two steps that we will follow in a general domain.

We assume that the Fourier transform $\hat w$ belongs to $C^\infty_c(\R^{n-1}\setminus\{0\})$. In this case all the functions below are smooth in $\R^n_+$ and decay at infinity together with their derivatives, and up to the boundary $W$, $\nabla_xW$ and $t^a\partial_tW$ are continuous. The general case follows by density.

\begin{lemma}\label{l:halfpoho}
Let $W$ be the solution of \eqref{cs}. Then
\begin{equation}\label{halfpoho}
\int_{\R^n_+}t^a(\partial_tW)^2=\frac{1+a}2\int_{\R^n_+}t^a\abs{\nabla W}^2 .
\end{equation}
\end{lemma}
\begin{proof}
Since $\dv(t^a\nabla W)=0$, a direct computation gives
\[
\dv\bigl(t^{1+a}\abs{\nabla W}^2e_n-2\,t^{1+a}\partial_tW\,\nabla W\bigr)=(1+a)\,t^a\abs{\nabla W}^2-2\,t^a(\partial_tW)^2 .
\]
The vector field on the left-hand side vanishes on $\{t=0\}$, because $\nabla_xW$ and $t^a\partial_tW$ are bounded and $-1<a<1$. So the result follows by integration.
\end{proof}

In particular, for $a=0$ the tangential and the normal derivatives of a harmonic function have the same energy.

\begin{proposition}\label{p:half}
\begin{enumerate}
\item Let $W$ be the harmonic extension of $w$. Among the functions $u\in H^m(\R^n_+)$ with $u=\dots=\partial_t^{m-2}u=0$ and $\partial_t^{m-1}u=w$ on $\{t=0\}$, the minimum of $\int\abs{D^mu}^2$ is attained at $u=\frac{t^{m-1}}{(m-1)!}W$ and it is equal to $m\,\ip{(-\Delta)^{1/2}w}w$.
\item Let $W$ be the solution of \eqref{cs} and let $u=\frac{t^{1+a}}{1+a}W$. Then
\[
\int_{\R^n_+}t^a\bigl(\dv(t^{-a}\nabla u)\bigr)^2=\frac1{1-s}\int_{\R^n_+}t^a\abs{\nabla W}^2=\frac{d_s}{1-s}\,\ip{(-\Delta)^sw}w,
\]
and this value is the minimum of the left-hand side among the functions $u+\varphi$ with $\varphi\in C^\infty_c(\R^n_+)$.
\end{enumerate}
\end{proposition}
\begin{proof}
(i) We take the Fourier transform in the variable $x$. By a dilation, it is enough to consider the frequencies with $\abs\xi=1$. Let $U(t)=\frac{t^{m-1}}{(m-1)!}e^{-t}$ and $\cP=\partial_t^2-1$. Then $\cP^mU=0$, $U^{(i)}(0)=0$ for $i\le m-2$, $U^{(m-1)}(0)=1$ and $U^{(m)}(0)=-m$. Let $\Phi$ be a function with $\Phi^{(i)}(0)=0$ for $i\le m-2$, that decays at infinity. Integrating by parts, the bilinear form associated to the energy, evaluated at $U$ and $\Phi$, is equal to
\[
-U^{(m)}(0)\,\Phi^{(m-1)}(0)=m\,\Phi^{(m-1)}(0).
\]
Observe that the terms with lower order derivatives of $U$ at $t=0$ vanish. If $\Phi^{(m-1)}(0)=0$ we obtain that $U$ is orthogonal to $\Phi$, and hence $U$ is the minimizer. With $\Phi=U$ we obtain that its energy is $m$.

(ii) From \eqref{cs} we have $t\Delta W=-a\,\partial_tW$. So
\[
\dv(t^{-a}\nabla u)=\dv\Bigl(We_n+\frac t{1+a}\nabla W\Bigr)=\partial_tW+\frac{1-a}{1+a}\,\partial_tW=\frac2{1+a}\,\partial_tW,
\]
and the first identity follows from \eqref{halfpoho}, since $\frac4{(1+a)^2}\cdot\frac{1+a}2=\frac1{1-s}$. The second one is \eqref{ds}. Now, the function $h=t^a\partial_tW$ satisfies the conjugate equation $\dv(t^{-a}\nabla h)=0$. In fact, by \eqref{cs} we have $\partial_th=-t^a\Delta_xW$, and then
\[
\dv(t^{-a}\nabla h)=\partial_t\Delta_xW-\partial_t\Delta_xW=0 .
\]
Therefore, for every $\varphi\in C^\infty_c(\R^n_+)$,
\[
\int_{\R^n_+}t^a\dv(t^{-a}\nabla u)\,\dv(t^{-a}\nabla\varphi)=\frac2{1+a}\int_{\R^n_+}h\,\dv(t^{-a}\nabla\varphi)=0,
\]
and the proof is complete.
\end{proof}

The two parts of the proposition can be put together. Let $b=a$ if $m$ is odd and $b=-a$ if $m$ is even. Let $\Delta_b=t^{-b}\dv(t^b\nabla\,\cdot\,)$, and let $D^m_b=\Delta_b^{m/2}$ if $m$ is even and $D^m_b=\nabla\Delta_b^{(m-1)/2}$ if $m$ is odd. The energy is $\int t^b\abs{D^m_bu}^2$. We define the datum of $u$ as the limit at $t=0$ of $\Delta_b^{(m-1)/2}u$ if $m$ is odd, and of $t^b\partial_t\Delta_b^{(m-2)/2}u$ if $m$ is even. If $s=\frac12$ and $u=\dots=\partial_t^{m-2}u=0$ on $\{t=0\}$, this is $\partial_t^{m-1}u$.

\begin{proposition}\label{p:cms}
Let $W$ be the solution of \eqref{cs}, and let $u$ be the multiple of $t^{m-1}W$, if $m$ is odd, or of $t^{m-2s}W$, if $m$ is even, whose datum is $w$. Then
\[
\int_{\R^n_+}t^b\abs{D^m_bu}^2=c_m(s)\int_{\R^n_+}t^a\abs{\nabla W}^2,
\]
and this value is the minimum of the left-hand side among the functions $u+\varphi$ with $\varphi\in C^\infty_c(\R^n_+)$. Here $c_1=1$ and
\begin{equation}\label{cms}
c_{2j}(s)=\frac j{j-s}\,c_{2j-1}(s),\qquad c_{2j+1}(s)=\frac{j+s}j\,c_{2j}(s)=\prod_{i=1}^j\frac{i+s}{i-s}.
\end{equation}
In particular $c_2(s)=\frac1{1-s}$ and $c_m(\frac12)=m$.
\end{proposition}
\begin{proof}
By the Fourier transform and a dilation it is enough to consider $\abs\xi=1$, and $\Delta_b$ becomes $B-1$, with $B=\partial_t^2+\frac bt\partial_t$. Let $W_b(t)$ be the decaying solution of $BW_b=W_b$ with $W_b(0)=1$. The functions $W_b(\sqrt\mu\,t)$ satisfy $Bf=\mu f$. Differentiating $i<m$ times with respect to $\mu$ at $\mu=1$ we obtain solutions of $(B-1)^mf=0$. With $\theta=t\partial_t$, they span the same space as the functions $\theta^iW_b$, $i<m$. Since $\theta^2W_b=t^2W_b+(1-b)\theta W_b$, this space contains $t^{2i}W_b$ if $2i\le m-1$ and $t^{2i}\theta W_b$ if $2i+1\le m-1$. If $m=2j+1$, then $W_b=W$ and we have $t^{2j}W$. If $m=2j$, then $b=-a$, the function $\theta W_{-a}$ is a multiple of $t^{2-2s}W$ (conjugate extensions, \cite{CS}), and we have $t^{2j-2s}W$. So in both cases $\Delta_b^mu=0$. Since $\Delta_b$ is symmetric with respect to $t^b\,dx\,dt$, integrating by parts we get $\int t^bD^m_bu\cdot D^m_b\varphi=0$ for every $\varphi\in C^\infty_c(\R^n_+)$, and hence $u$ is the minimizer.

Write $W=1+\kappa t^{2s}+O(t^2)$. The energy of $W$ is $-\lim t^aW'=-2s\kappa$. Integrating by parts, the energy of order $2m$ is $-\lim t^b\partial_t\Delta_b^ju$ if $m=2j+1$ and $-\lim\Delta_b^ju$ if $m=2j$, when the datum is $1$. The other boundary terms vanish, because the expansion of $u$ at $t=0$ begins with $t^{m-1}$ or $t^{m-2s}$. Since $B\,t^p=p(p-1+b)\,t^{p-2}$, the datum is read in the first term of $W$ and the energy in the second one. For $m=2j+1$ the quotient of the two, without the minus sign, is
\[
2s\kappa\ \frac{\prod_{i=1}^j4i(i+s)}{\prod_{i=1}^j4i(i-s)},
\]
and for $m=2j$ it is
\[
\kappa\ \frac{\prod_{i=1}^j4i(i-1+s)}{\prod_{i=1}^j2(i-s)\,\prod_{i=1}^{j-1}2i}=2s\kappa\ \frac{j\prod_{i=1}^{j-1}(i+s)}{\prod_{i=1}^j(i-s)} .
\]
Dividing by $2s\kappa$, which is the energy of $W$ with the same sign, we get \eqref{cms}.
\end{proof}

\begin{remark}\label{r:fichera}
The biharmonic extension is related to the harmonic one also by duality. In fact, for every domain and metric that satisfy \eqref{A}, Fichera's principle \cite{Fi} gives
\[
q(w)=\sup_{0\ne h\in L^2(\Gamma)}\frac{\bigl(\int_\Gamma hw\,ds\bigr)^2}{\int_\Omega\abs{Ph}^2} ,
\]
where $Ph$ is defined by \eqref{P} below. Indeed, if $u$ is the minimizer in \eqref{q}, then $\int_\Gamma hw\,ds=-\int_\Omega Ph\,\Delta u$ by \eqref{P}, and $\Delta u$ is an $L^2$ limit of functions $Ph$, because it is orthogonal to $\Delta(H^2_0(\Omega))$.
So the harmonic problem is related to the Dirichlet energy of the harmonic extension, and the biharmonic one to the inverse of its $L^2$ norm. For $\vr=1$ this says that $\lambda_k=s_k(P)^{-2}$, where $s_k(P)$ are the singular values of $P:L^2(\Gamma)\to L^2(\Omega)$. See \cite{FL} for the relation between the corresponding eigenvalues.
\end{remark}

\section{The biharmonic problem}\label{sec:two}

This section is devoted to the proof of Theorem~\ref{t:main}. We denote by $C$ a constant that depends only on $\Omega$ and $g$, unless we say otherwise, and that may change from line to line. We write $\xi\cdot\zeta$ for the inner product given by $g$. Since $\nu$ is the inward normal, the divergence theorem reads $\int_\Omega\dv Z=-\int_\Gamma Z\cdot\nu\,ds$.

\subsection{Preliminaries}
Let
\[
\cH:=H^2(\Omega)\cap H^1_0(\Omega).
\]
If \eqref{A} holds, then $\Delta:\cH\to L^2(\Omega)$ is an isomorphism, see \cite[Section~2.2]{Gr} or \cite[Theorem~4.18]{McL}, whose results we use in local charts. In particular, $\norm u_{H^2(\Omega)}\le C\norm{\Delta u}$ for $u\in\cH$. Moreover, $\dn:\cH\to H^{1/2}(\Gamma)$ is bounded, because $\nabla u\in H^1(\Omega)$ and $\nu$ is Lipschitz.

For $h\in L^2(\Gamma)$ we define $Ph\in L^2(\Omega)$ by
\begin{equation}\label{P}
\int_\Omega Ph\;\Delta\varphi=-\int_\Gamma h\,\dn\varphi\,ds\qquad\text{for every }\varphi\in\cH .
\end{equation}
Then
\begin{equation}\label{Pbound}
\norm{Ph}\le C\norm h,
\end{equation}
and for $h\in H^{1/2}(\Gamma)$ we recover the harmonic extension. We denote by $\cV\subset H^{1/2}(\Gamma)$ the set of traces of harmonic functions of $H^2(\Omega)$. Observe that $\cV$ is also the set of traces of $H^2(\Omega)$, since for $f\in H^2(\Omega)$ the function $f-u$ is harmonic if $u\in\cH$ solves $\Delta u=\Delta f$. In particular, $\cV$ is dense in $H^{1/2}(\Gamma)$ and in $H^1(\Gamma)$.

We will need a function that plays the role of the variable $t$ of the half-space.

\begin{lemma}\label{l:rho}
Assume \eqref{A}. There is $\sigma\in C^{1,1}(\overline\Omega)$ with $\sigma>0$ in $\Omega$, and $\sigma=0$, $\nabla\sigma=\nu$ on $\Gamma$. Under \eqref{Aplus} one can take $\sigma\in C^{2,1}(\overline\Omega)$.
\end{lemma}
\begin{proof}
Near a point of $\Gamma$ take coordinates $(x',x_n)$ of class $C^{1,1}$ (resp.\ $C^{2,1}$) in which $\Omega=\{x_n>0\}$. The function $b(x')=\abs{dx_n}_g^{-1}(x',0)$ is Lipschitz (resp.\ $C^{1,1}$). Let $\sigma(x)=x_n\,(b*\phi_{x_n})(x')$, where $\phi_t$ is a standard mollifier at scale $t$. The function $(b*\phi_{x_n})(x')$ has bounded derivatives up to order $1$ (resp.\ $2$), and its derivatives of the next order are $O(1/x_n)$. Therefore $\sigma$ is $C^{1,1}$ (resp.\ $C^{2,1}$) up to $\{x_n=0\}$, and there $d\sigma=b\,dx_n$ is the unit inward conormal. All these local functions have the same value and the same differential on $\Gamma$, so they can be glued with a smooth partition of unity. The result is positive in $\Omega$ near $\Gamma$, and it can be modified away from $\Gamma$ to be positive in $\Omega$.
\end{proof}

We fix $\sigma$ as in the lemma. Observe that $\sigma$ is comparable with the distance to $\Gamma$ and that
\begin{equation}\label{grad}
\bigl|\,\abs{\nabla\sigma}^2-1\bigr|\le C\sigma\qquad\text{in }\Omega,
\end{equation}
since $\abs{\nabla\sigma}^2$ is Lipschitz and it is equal to $1$ on $\Gamma$. We write $\partial W=\nabla\sigma\cdot\nabla W$, and we define the tensor
\begin{equation}\label{E}
E(\xi,\zeta)=\Delta\sigma\;\xi\cdot\zeta-2\,D^2\sigma(\xi,\zeta),
\end{equation}
that is bounded under \eqref{A}. We also write $E\xi$ for the vector given by $E\xi\cdot\zeta=E(\xi,\zeta)$.

\subsection{Estimates for the harmonic extension}

\begin{lemma}\label{l:W}
Assume \eqref{A}, let $w\in H^{1/2}(\Gamma)$ and $W=Pw$. Then
\begin{align}
&\int_\Omega\sigma^2\abs{\nabla W}^2\le C\norm W^2\le C\norm w^2,\qquad\int_\Omega\sigma\abs{\nabla W}^2\le C\norm w^2,\label{w1}\\
&\Bigl|\int_\Omega(\partial W)^2-\tfrac12\,\DN(w)\Bigr|\le C\norm w^2 .\label{w2}
\end{align}
Moreover, if $w\ne0$ and $\delta=\norm w^2/\hnorm w^2$, then
\begin{equation}\label{w3}
\int_\Omega(\sigma+\delta)\abs{\nabla W}^2\le C\norm w^2\qquad\text{and}\qquad\int_\Omega\frac{W^2}{\sigma+\delta}\le C\,\ell(w)\,\norm w^2 .
\end{equation}
\end{lemma}
\begin{proof}
All the terms are continuous in $H^{1/2}(\Gamma)$ (away from $w=0$ in the case of \eqref{w3}), so we can assume that $w\in\cV$, and hence $W\in H^2(\Omega)$. Multiplying $\Delta W=0$ by $\sigma^2W$ and integrating by parts,
\[
\int_\Omega\sigma^2\abs{\nabla W}^2=-2\int_\Omega\sigma W\,\partial W\le C\norm W\Bigl(\int_\Omega\sigma^2\abs{\nabla W}^2\Bigr)^{1/2},
\]
and the first estimate follows from \eqref{Pbound}. If we multiply by $\sigma W$, we obtain
\[
\int_\Omega\sigma\abs{\nabla W}^2=-\frac12\int_\Omega\nabla\sigma\cdot\nabla(W^2)=\frac12\int_\Gamma w^2\,ds+\frac12\int_\Omega W^2\Delta\sigma\le C\norm w^2 .
\]

In order to prove \eqref{w2} we use a Pohozaev type identity. Given a Lipschitz vector field $Y$, since $\Delta W=0$ we have
\begin{equation}\label{poho}
\dv\bigl(\abs{\nabla W}^2Y-2(Y\cdot\nabla W)\nabla W\bigr)=\abs{\nabla W}^2\dv Y-2\,\nabla_{\nabla W}Y\cdot\nabla W .
\end{equation}
We take $Y=\sigma\nabla\sigma$, that vanishes on $\Gamma$. In this case $\dv Y=\abs{\nabla\sigma}^2+\sigma\Delta\sigma$ and $\nabla_\xi Y\cdot\xi=(\nabla\sigma\cdot\xi)^2+\sigma D^2\sigma(\xi,\xi)$. Then, integrating \eqref{poho},
\begin{equation}\label{id}
\int_\Omega\Bigl(\abs{\nabla\sigma}^2\abs{\nabla W}^2-2(\partial W)^2\Bigr)=-\int_\Omega\sigma\,E(\nabla W,\nabla W).
\end{equation}
Now \eqref{w2} follows from \eqref{grad}, \eqref{w1} and the fact that $E$ is bounded.

It remains to prove \eqref{w3}. The first estimate is immediate from \eqref{w1}, since $\delta\DN(w)\le\norm w^2$. For the second one, let $t_0>0$ be such that $\abs{\nabla\sigma}\ge\frac12$ in $\{\sigma\le t_0\}$. For $0<t<t_0$ we multiply $\Delta W=0$ by $(\sigma-t)_+W$ and we integrate by parts. As in the proof of \eqref{w1}, we get
\[
\int_{\{\sigma=t\}}W^2\abs{\nabla\sigma}\,ds=2\int_\Omega(\sigma-t)_+\abs{\nabla W}^2-\int_{\{\sigma>t\}}W^2\Delta\sigma\le C\norm w^2,
\]
with $C$ independent of $t$. Then, by the coarea formula,
\[
\int_{\{\sigma<t_0\}}\frac{W^2}{\sigma+\delta}=\int_0^{t_0}\frac1{t+\delta}\int_{\{\sigma=t\}}\frac{W^2}{\abs{\nabla\sigma}}\,ds\,dt\le C\norm w^2\log\Bigl(1+\frac{t_0}\delta\Bigr)\le C\,\ell(w)\,\norm w^2 .
\]
In $\{\sigma\ge t_0\}$ the integral is bounded by $t_0^{-1}\norm W^2\le C\norm w^2$, and the proof is complete.
\end{proof}

\subsection{The energy of the test function}

\begin{proposition}\label{p:upper}
Assume \eqref{A}. For every $w\in H^{1/2}(\Gamma)$, $w\ne0$, the function $u=\sigma Pw$ belongs to $\cH$, $\dn u=w$, and
\[
\Bigl|\int_\Omega\abs{\Delta u}^2-2\DN(w)\Bigr|\le C\norm w^2\,\ell(w)^{1/2}.
\]
Under \eqref{Aplus} the right-hand side can be replaced by $C\norm w^2$.
\end{proposition}
\begin{proof}
Assume first that $w\in\cV$, and let $W=Pw\in H^2(\Omega)$. Then $u\in\cH$, $\dn u=w$ and $\Delta u=2\partial W+W\Delta\sigma$. Therefore,
\begin{equation}\label{expand}
\int_\Omega\abs{\Delta u}^2=4\int_\Omega(\partial W)^2+4\int_\Omega W\Delta\sigma\,\partial W+\int_\Omega W^2(\Delta\sigma)^2 .
\end{equation}
By \eqref{w2}, the first term is $2\DN(w)+O(\norm w^2)$. By \eqref{Pbound}, the third one is $O(\norm w^2)$. For the second one, we use the Cauchy--Schwarz inequality and \eqref{w3}, with $\delta=\norm w^2/\hnorm w^2$, and we obtain
\[
\Bigl|\int_\Omega W\Delta\sigma\,\partial W\Bigr|\le C\Bigl(\int_\Omega\frac{W^2}{\sigma+\delta}\Bigr)^{1/2}\Bigl(\int_\Omega(\sigma+\delta)\abs{\nabla W}^2\Bigr)^{1/2}\le C\norm w^2\,\ell(w)^{1/2}.
\]

If \eqref{Aplus} holds, then $\Delta\sigma$ is Lipschitz and the second term is equal to
\[
2\int_\Omega\Delta\sigma\,\nabla\sigma\cdot\nabla(W^2)=-2\int_\Gamma w^2\Delta\sigma\,ds-2\int_\Omega W^2\dv(\Delta\sigma\,\nabla\sigma)=O(\norm w^2).
\]

Finally, for a general $w$ we take $w_j\in\cV$ with $w_j\to w$ in $H^{1/2}(\Gamma)$. Notice that $\norm w^2\,\ell(w)^{1/2}\le C\norm w\,\hnorm w$, because $\log^{1/2}(2+x)\le C\sqrt x$ for $x\ge1$. Then, by the estimate already proved, $\sigma Pw_j$ is a Cauchy sequence in $\cH$. Its limit is $\sigma Pw$, and the result follows.
\end{proof}

In particular, $\dn:\cH\to H^{1/2}(\Gamma)$ is onto, the minimum in \eqref{q} is attained at a function that depends linearly on $w$, and $q$ is a continuous quadratic form on $H^{1/2}(\Gamma)$. Moreover, since $\dn$ is bounded,
\begin{equation}\label{qcoer}
q(w)\ge c\,\hnorm w^2 .
\end{equation}

Let us now recall the variational characterization of the eigenvalues. Let $\vr\in L^p(\Gamma)$ with $p>n-1$, $\vr\ge0$ and $\vr\not\equiv0$. By H\"older's inequality and the compactness of the Sobolev embeddings of $H^{1/2}(\Gamma)$, the form $\int_\Gamma\vr w^2\,ds$ is compact in $H^{1/2}(\Gamma)$. Therefore, problem \eqref{bs} has a discrete spectrum, and
\begin{equation}\label{minmax}
\lambda_k=\min_{\substack{L\subset H^{1/2}(\Gamma)\\ \dim L=k}}\ \max_{0\ne w\in L}\frac{q(w)}{\int_\Gamma\vr w^2\,ds},
\qquad
\eta_k=\min_{\substack{L\subset H^{1/2}(\Gamma)\\ \dim L=k}}\ \max_{0\ne w\in L}\frac{\DN(w)}{\int_\Gamma\vr w^2\,ds},
\end{equation}
where the second formula will be used only for $\vr\ge\vr_0>0$. In fact, the first formula is usually stated for subspaces of $\cH$ and the quotient $\int_\Omega\abs{\Delta u}^2/\int_\Gamma\vr(\dn u)^2$. If this quotient is bounded on a subspace, then $\dn$ is injective there, and so both formulas are equivalent.

\subsection{The test function is almost biharmonic}

\begin{proposition}\label{p:near2}
Assume \eqref{A}. For every $w\in H^{1/2}(\Gamma)$ and $u=\sigma Pw$,
\[
0\le\int_\Omega\abs{\Delta u}^2-q(w)\le C\int_\Omega\abs{Pw}^2\le C\norm w^2 .
\]
\end{proposition}
\begin{proof}
If $v\in\cH$ and $\dn v=w$, then $v=u-\varphi$ with $\varphi\in H^2_0(\Omega)$, and so \eqref{orto} holds. By density, it is enough to prove that
\begin{equation}\label{almost}
\Bigl|\int_\Omega\Delta u\,\Delta\varphi\Bigr|\le C\norm{Pw}\,\norm{\Delta\varphi}
\end{equation}
for $w\in\cV$ and $\varphi\in C^{1,1}(\overline\Omega)$ with compact support in $\Omega$.

Let $W=Pw$. We claim that
\begin{equation}\label{claim}
\int_\Omega\nabla(\partial W)\cdot\nabla\varphi=-\int_\Omega E(\nabla W,\nabla\varphi).
\end{equation}
In fact, almost everywhere in $\Omega$ we have
\[
\nabla\sigma\cdot\nabla(\nabla W\cdot\nabla\varphi)=\nabla(\partial W)\cdot\nabla\varphi+\nabla W\cdot\nabla(\nabla\sigma\cdot\nabla\varphi)-2D^2\sigma(\nabla W,\nabla\varphi).
\]
We integrate this identity. The left-hand side gives $-\int_\Omega\Delta\sigma\,\nabla W\cdot\nabla\varphi$, and the second term on the right-hand side vanishes, since $W$ is harmonic and $\nabla\sigma\cdot\nabla\varphi$ is Lipschitz with compact support. This proves the claim.

Since $\Delta u=2\partial W+W\Delta\sigma$, from \eqref{claim} we obtain
\[
\int_\Omega\Delta u\,\Delta\varphi=2\int_\Omega E(\nabla W,\nabla\varphi)+\int_\Omega W\Delta\sigma\,\Delta\varphi\le C\bigl(\norm{\sigma\nabla W}\,\norm{\sigma^{-1}\nabla\varphi}+\norm W\,\norm{\Delta\varphi}\bigr).
\]
Now, by Hardy's inequality applied to $\nabla\varphi$ and by $H^2$ regularity,
\[
\norm{\sigma^{-1}\nabla\varphi}\le C\norm\varphi_{H^2(\Omega)}\le C\norm{\Delta\varphi},
\]
and \eqref{almost} follows from the first estimate in \eqref{w1}. The last inequality of the statement is \eqref{Pbound}.
\end{proof}

\begin{remark}\label{r:explicit}
From Proposition~\ref{p:near2}, \eqref{expand} and \eqref{id} we obtain, for every domain and metric that satisfy \eqref{A},
\begin{multline}\label{explicit}
q(w)=2\DN(w)+2\int_\Omega(\abs{\nabla\sigma}^2-1)\abs{\nabla W}^2+2\int_\Omega\sigma\,E(\nabla W,\nabla W)\\
+4\int_\Omega\Delta\sigma\,W\,\partial W+O\bigl(\norm W^2\bigr),\qquad W=Pw .
\end{multline}
So the three integrals are an explicit formula for the second term in the comparison. For smooth data we compute them in Remark~\ref{r:direct}.
\end{remark}

\subsection{Proof of Theorem \ref{t:main}}
Estimate \eqref{main}, and its improvement under \eqref{Aplus}, follow from Propositions~\ref{p:upper} and~\ref{p:near2}.

For the eigenvalues, let $R=\int_\Gamma\vr w^2\,ds$ and $t(w)=\DN(w)/R$. We have $\norm w^2\le R/\vr_0$ and
\[
\norm w^2\,\ell(w)^{1/2}=x\log^{1/2}\Bigl(3+\frac{t(w)R}x\Bigr),\qquad x=\norm w^2 .
\]
The right-hand side is an increasing function of $x$, and so it is bounded by its value at $x=R/\vr_0$, that is, by $CR\log^{1/2}(2+t(w))$, where $C$ depends on $\vr_0$. Then, from \eqref{main} we get
\[
2t(w)-C\log^{1/2}(2+t(w))\le\frac{q(w)}{\int_\Gamma\vr w^2\,ds}\le2t(w)+C\log^{1/2}(2+t(w)).
\]
The function $t\mapsto2t+C\log^{1/2}(2+t)$ is increasing, so \eqref{minmax} implies that $\lambda_k\le2\eta_k+C\log^{1/2}(2+\eta_k)$. For the lower bound we use the function $f(t)=\inf_{r\ge t}\bigl(2r-C\log^{1/2}(2+r)\bigr)$, that is nondecreasing and satisfies $f(t)\ge2t-C'\log^{1/2}(2+t)$. If \eqref{Aplus} holds, the logarithms do not appear.\qed

\begin{remark}\label{r:twin}
There is a second biharmonic Steklov problem, where the roles of $u$ and $\dn u$ are interchanged, namely $\Delta^2u=0$ in $\Omega$ with $\dn u=0$ and $\dn\Delta u=\mu u$ on $\Gamma$. This problem can be reduced to the previous one. In fact, let $f\in\cV$ and $w\in H^{1/2}(\Gamma)$. If $u=f$ and $\dn u=w$ on $\Gamma$, then $u-Pf$ vanishes on $\Gamma$, it has normal derivative $w+\DN f$, and $\Delta(u-Pf)=\Delta u$. Hence
\begin{equation}\label{square}
\min\Bigl\{\int_\Omega\abs{\Delta u}^2:\ u=f,\ \dn u=w\ \text{ on }\Gamma\Bigr\}=q(w+\DN f).
\end{equation}
So the eigenvalues $\mu_k$ are the min--max values of $q(\DN f)/\norm f^2$. If $\norm f=1$ and $\tau=\ip{\DN^3f}f$, then $\norm{\DN f}^2\le\tau^{2/3}$ by Jensen's inequality, and Theorem~\ref{t:main} gives
\[
\abs{q(\DN f)-2\tau}\le C(1+\tau^{2/3})\log^{1/2}(2+\tau),
\]
where we have used again that $x\mapsto x\log^{1/2}(3+\tau/x)$ is increasing. Arguing as above, $\mu_k=2\eta_k^3+O\bigl((1+\eta_k^2)\log^{1/2}(2+\eta_k)\bigr)$, where $\eta_k$ are the eigenvalues of \eqref{hs} with $\vr=1$. Under \eqref{Aplus}, or if $g$ is smooth and $\Gamma$ is of class $C^{1,1}$ by Theorem~\ref{t:poli}, the logarithm does not appear. In particular $\mu_k\sim2\eta_k^3$; for smooth data this is the leading term obtained by Liu in \cite{Liu12}, whose eigenvalues are the numbers $\mu_k^{1/3}$. In the unit ball $\mu=\eta^2(2\eta+n)$, so the error $O(\eta_k^2)$ cannot be improved. In the half-space the right-hand side of \eqref{square} is $2\norm{\Lambda^{1/2}(w+\Lambda f)}^2$, with $\Lambda=(-\Delta)^{1/2}$. For $w=0$ it is $2\ip{\Lambda^3f}f$, that corresponds to the extension of $(-\Delta)^{3/2}$ considered in \cite{Ya}.
\end{remark}

\section{Weyl's law}\label{sec:weyl}

In this section we deduce Corollary~\ref{c:weyl} from Theorem~\ref{t:main}. Since the same argument will be used for the operators $\Delta^m$, we consider a general quadratic form that is close to $m\DN$. We write $d=n-1$ and $\Lambda=(-\Delta_\Gamma)^{1/2}$, where $\Delta_\Gamma$ is the Laplacian of $\Gamma$ with the induced metric. Observe that under \eqref{A} this metric is only Lipschitz. The domain of $\Lambda$ is $H^1(\Gamma)$ and its form domain is $H^{1/2}(\Gamma)$.

\subsection{The Dirichlet-to-Neumann operator and the Laplacian of the boundary}
For smooth data it is well known that $\DN-\Lambda$ is a pseudodifferential operator of order zero. We need the following version for data of low regularity, that is an operator form of the eigenvalue estimates of \cite{PS,Xi}.

\begin{proposition}\label{p:DN}
Under \eqref{A}, the domain of $\DN$ is $H^1(\Gamma)$, and $\DN-\Lambda$ extends to a bounded operator in $L^2(\Gamma)$.
\end{proposition}
\begin{proof}
Let $w\in\cV$ and $W=Pw$. We integrate \eqref{poho} with $Y=\nabla\sigma$. Since $\nabla\sigma=\nu$ on $\Gamma$ and $\abs{\nabla W}^2=(\dn W)^2+\abs{\nabla_\Gamma w}^2$ there,
\begin{equation}\label{rellich}
\norm{\DN w}^2-\norm{\nabla_\Gamma w}^2=\int_\Omega E(\nabla W,\nabla W).
\end{equation}
The right-hand side is bounded by $C\norm{\nabla W}^2=C\ip{\DN w}w$. Hence $\norm{\DN w}+\norm w$ and $\norm w_{H^1(\Gamma)}$ are equivalent on $\cV$. If $h\in H^{1/2}(\Gamma)$ and $w=(\DN+1)^{-1}h\in H^{1/2}(\Gamma)$, then $W=Pw$ is harmonic with $-\dn W=h-w\in H^{1/2}(\Gamma)$, so $W\in H^2(\Omega)$ and $w\in\cV$. Therefore $\cV$ is a core of $\DN$. It is also dense in $H^1(\Gamma)$, and the first statement follows.

Let $A=\DN+1$, $B=\Lambda+1$ and $D=A-B$, all defined on $H^1(\Gamma)$. By \eqref{rellich},
\[
r(v,w):=\ip{Av}{Aw}-\ip{Bv}{Bw}
\]
satisfies $\abs{r(w,w)}\le C\hnorm w^2$ for $w\in H^1(\Gamma)$, and hence $\abs{r(v,w)}\le C\hnorm v\hnorm w\le C\norm{B^{1/2}v}\,\norm{A^{1/2}w}$. For $x,z\in H^1(\Gamma)$ let $x_t=e^{-tB}x$ and $z_t=e^{-tA}z$. For $t>0$,
\[
-\frac d{dt}\ip{Dx_t}{z_t}=\ip{DBx_t}{z_t}+\ip{Dx_t}{Az_t}=\ip{Ax_t}{Az_t}-\ip{Bx_t}{Bz_t}=r(x_t,z_t).
\]
Since $\ip{Dx_t}{z_t}\to0$ as $t\to\infty$, we get
\[
\abs{\ip{Dx}z}\le C\int_0^\infty\norm{B^{1/2}e^{-tB}x}\,\norm{A^{1/2}e^{-tA}z}\,dt\le\frac C2\norm x\,\norm z,
\]
by the Cauchy--Schwarz inequality and $\int_0^\infty\norm{B^{1/2}e^{-tB}x}^2dt=\frac12\norm x^2$.
\end{proof}

\begin{remark}\label{r:mu}
As a consequence of Theorem~\ref{t:main} and Proposition~\ref{p:DN} we have $\abs{q(w)-2\ip{\Lambda w}w}\le C\norm w^2\,\ell(w)^{1/2}$. So, for $\vr=1$, we can also compare $\lambda_k$ with the eigenvalues $0=\mu_1\le\mu_2\le\dots$ of $-\Delta_\Gamma$. We obtain $\lambda_k=2\sqrt{\mu_k}+O(\log^{1/2}(2+\mu_k))$ under \eqref{A}, and $\lambda_k=2\sqrt{\mu_k}+O(1)$ under \eqref{Aplus}.
\end{remark}

\subsection{Counting functions}
Let $a$ be a continuous quadratic form in $H^{1/2}(\Gamma)$ with $a(w)\ge c\hnorm w^2$ for some $c>0$, and let $0\le\vr\in L^p(\Gamma)$, $p>d$. We denote by $N(\tau;a,\vr)$ the largest dimension of a subspace of $H^{1/2}(\Gamma)$ where $a(w)\le\tau\int_\Gamma\vr w^2$. This is the number of eigenvalues greater than or equal to $1/\tau$ of the compact operator $T_\vr$ that represents $\int\vr w^2$ in the Hilbert space $(H^{1/2}(\Gamma),a)$. By \eqref{minmax}, $\#\{k:\lambda_k\le\tau\}=N(\tau;q,\vr)$. Observe that $N$ is nonincreasing in $a$, nondecreasing in $\vr$ and in $\tau$, and that $N(\tau;\alpha a,\vr)=N(\tau/\alpha;a,\vr)$ for $\alpha>0$. Moreover, by Weyl's inequality for $T_{\vr_1}+T_{\vr_2}$,
\begin{equation}\label{sub}
N(\tau;a,\vr_1+\vr_2)\le N\Bigl(\frac\tau{1-\theta};a,\vr_1\Bigr)+N\Bigl(\frac\tau\theta;a,\vr_2\Bigr),\qquad0<\theta<1 .
\end{equation}
We write $\Lambda+\kappa$ also for the quadratic form $\ip{(\Lambda+\kappa)w}w$.

The next two results are known, see \cite{BS80} for the general theory. We include the proofs in order to make the paper self-contained, since they are short for the weights and metrics that we consider here.

\begin{lemma}\label{l:cwikel}
Let $p>d$ and $\kappa>0$. Then $N(\tau;\Lambda+\kappa,\vr)\le C\,\norm\vr_{L^p(\Gamma)}^d\,\tau^d$ for all $\tau>0$ and $0\le\vr\in L^p(\Gamma)$, with $C=C(\Gamma,g,p,\kappa)$.
\end{lemma}
\begin{proof}
We may take $\kappa=1$, since the forms $\Lambda+\kappa$ and $\Lambda+1$ are comparable. Let $B=\Lambda+1$, $b=\vr^{1/2}$ and $r=2p>2d$. The eigenvalues of $T_\vr$ are the squares of the singular numbers of $bB^{-1/2}$, so it is enough to show that
\begin{equation}\label{sm}
s_m(bB^{-1/2})\le C\norm b_{L^r(\Gamma)}\,m^{-1/(2d)},\qquad m\ge1 .
\end{equation}
Let $E_j$ be the spectral projection of $B$ on $[2^j,2^{j+1})$, $j\ge0$. In charts, $-\Delta_\Gamma$ is a uniformly elliptic operator in divergence form with bounded coefficients. Nash's inequality holds on $\Gamma$ in the form $\norm w^{2+4/d}\le C\norm w^2_{H^1(\Gamma)}\norm w^{4/d}_{L^1(\Gamma)}$, by the Euclidean inequality and a partition of unity. It implies that the heat kernel satisfies $k_t(x,x)\le Ct^{-d/2}$ for $0<t\le1$; see \cite[Section~2.4]{Da}. It follows that the kernels of the spectral projections of $B$ on $[1,R)$, $R\ge1$, are bounded by $CR^d$ on the diagonal. Hence $\sum_{j<J}E_j$ has rank at most $C2^{Jd}$, and $\norm{bE_j}_{\Sch_2}^2=\int_\Gamma b^2E_j(x,x)\,ds\le C2^{jd}\norm b_{L^2}^2$. Interpolating (with the analytic family $b^{rz/2}E_j$, $0\le\operatorname{Re}z\le1$, defined as $0$ where $b=0$; the range of $E_j$ consists of bounded functions) between this estimate and $\norm{E_j}\le1$, we get $\norm{bE_j}_{\Sch_r}\le C2^{jd/r}\norm b_{L^r}$. Since $r>2d$,
\[
\Bigl\|\sum_{j\ge J}bE_jB^{-1/2}\Bigr\|_{\Sch_r}\le C\norm b_{L^r}\sum_{j\ge J}2^{-j/2+jd/r}\le C\norm b_{L^r}2^{-J(1/2-d/r)} .
\]
The $m$-th singular number of an operator is at most $m^{-1/r}$ times its $\Sch_r$ norm. For $m\approx2^{Jd}$ this gives $C\norm b_{L^r}2^{-J/2}$, and \eqref{sm} follows.
\end{proof}

\begin{proposition}\label{p:weylL}
Let $\kappa>0$ and $0\le\vr\in L^p(\Gamma)$, $p>d$. Then $\displaystyle\lim_{\tau\to\infty}\tau^{-d}N(\tau;\Lambda+\kappa,\vr)=\frac{\omega_d}{(2\pi)^d}\int_\Gamma\vr^d\,ds$.
\end{proposition}
\begin{proof}
\emph{Step 1: smooth data.} Suppose that $\Gamma$ is a smooth compact manifold with a smooth metric, and that $\vr$ is smooth and positive. Then $N(\tau;\Lambda+\kappa,\vr)$ is the counting function of the operator $\vr^{-1/2}(\Lambda+\kappa)\vr^{-1/2}$, a positive elliptic pseudodifferential operator of order $1$ with principal symbol $\abs\xi/\vr(x)$. The result is the classical Weyl law \cite{Ho}.

\emph{Step 2: smooth metric, $\vr\in L^p$.} Let $\vr'>0$ be smooth. Since $\vr\le\vr'+\abs{\vr-\vr'}$, by \eqref{sub}, Step~1 and Lemma~\ref{l:cwikel},
\[
\limsup_{\tau\to\infty}\tau^{-d}N(\tau;\Lambda+\kappa,\vr)\le\frac{\omega_d}{(2\pi)^d(1-\theta)^d}\int_\Gamma(\vr')^d\,ds+\frac C{\theta^d}\norm{\vr-\vr'}_{L^p}^d .
\]
We let $\vr'\to\vr$ in $L^p(\Gamma)$ and then $\theta\to0$. Exchanging the roles of $\vr$ and $\vr'$ we obtain the lower bound for the $\liminf$.

\emph{Step 3: the general case.} The compact $C^1$ manifold $\Gamma$ has a compatible $C^\infty$ structure \cite[Theorem~2.2.9]{Hi}, in which the metric $g_\Gamma$ is continuous. Given $\gamma>1$, there is a smooth metric $h$ on $\Gamma$ such that
\[
\gamma^{-1}\int w^2ds_h\le\int w^2ds_g\le\gamma\int w^2ds_h,\qquad
\gamma^{-1}\int\abs{\nabla w}_h^2ds_h\le\int\abs{\nabla w}_g^2ds_g\le\gamma\int\abs{\nabla w}^2_hds_h ,
\]
and $\gamma^{-1}ds_h\le ds_g\le\gamma\,ds_h$. If $S\ge0$ is the self-adjoint operator associated with a closed form $a$ in a Hilbert space with norm $\norm\cdot$, the spectral theorem gives
\[
\ip{S^{1/2}w}w=\frac2\pi\int_0^\infty\inf_{w=w_0+w_1}\bigl(\norm{w_0}^2+t^2a(w_1)\bigr)\frac{dt}{t^2},
\]
because the infimum equals $\ip{t^2S(1+t^2S)^{-1}w}w$. The right-hand side is monotone in the norm and in the form. Hence the forms $\Lambda_g+\kappa$ and $\Lambda_h+\kappa$, each one computed in its own $L^2$ space, differ at most by a factor $\gamma$. The integrals $\int\vr w^2$ with respect to $ds_g$ and $ds_h$ also differ at most by a factor $\gamma$. So $N_g(\tau;\Lambda_g+\kappa,\vr)\le N_h(\gamma^2\tau;\Lambda_h+\kappa,\vr)$, and there is a similar inequality in the opposite direction. By Step~2,
\[
\limsup_{\tau\to\infty}\tau^{-d}N_g(\tau;\Lambda_g+\kappa,\vr)\le\frac{\omega_d\gamma^{2d}}{(2\pi)^d}\int_\Gamma\vr^d\,ds_h\le\frac{\omega_d\gamma^{2d+1}}{(2\pi)^d}\int_\Gamma\vr^d\,ds_g,
\]
and similarly for the $\liminf$. We conclude by letting $\gamma\to1$.
\end{proof}

\subsection{Proof of Corollary \ref{c:weyl}}
Corollary~\ref{c:weyl} is the case $m=2$ of the following result, by \eqref{qcoer} and Theorem~\ref{t:main}, since $\norm w^2\,\ell(w)^{1/2}\le C\norm w\,\hnorm w$.

\begin{proposition}\label{p:weylq}
Assume \eqref{A} and let $m\ge1$. Let $q$ be a continuous quadratic form in $H^{1/2}(\Gamma)$ such that $q(w)\ge c\hnorm w^2$ for some $c>0$, and $\abs{q(w)-m\DN(w)}\le C\norm w\hnorm w$. Let $0\le\vr\in L^p(\Gamma)$, $p>d$. Then
\[
\lim_{\tau\to\infty}\tau^{-d}N(\tau;q,\vr)=\frac{\omega_d}{(2\pi m)^d}\int_\Gamma\vr^d\,ds .
\]
\end{proposition}
\begin{proof}
Let $0<\eps<1$. By Proposition~\ref{p:DN} and the inequality $\hnorm w^2\le\ip{\Lambda w}w+C\norm w^2$, there is $C_\eps>0$ such that
\begin{equation}\label{sandwich}
(m-\eps)\ip{\Lambda w}w-C_\eps\norm w^2\le q(w)\le(m+\eps)\ip{\Lambda w}w+C_\eps\norm w^2 .
\end{equation}

We begin with the upper bound. Let $\delta>0$ and $\tau\ge(C_\eps+m)/\delta$. If $q(w)\le\tau\int_\Gamma\vr w^2$, then
\[
(m-\eps)\ip{(\Lambda+1)w}w\le\tau\int_\Gamma\vr w^2+(C_\eps+m)\norm w^2\le\tau\int_\Gamma(\vr+\delta)w^2 .
\]
Hence $N(\tau;q,\vr)\le N\bigl(\tfrac\tau{m-\eps};\Lambda+1,\vr+\delta\bigr)$, and by Proposition~\ref{p:weylL}
\[
\limsup_{\tau\to\infty}\tau^{-d}N(\tau;q,\vr)\le\frac{\omega_d}{(2\pi)^d(m-\eps)^d}\int_\Gamma(\vr+\delta)^d\,ds .
\]

For the lower bound, we can assume that $C_\eps\ge1$. By \eqref{sandwich}, $q\le(m+\eps)(\Lambda+C_\eps)$, and so $N(\tau;q,\vr)\ge N\bigl(\tfrac\tau{m+\eps};\Lambda+C_\eps,\vr\bigr)$. Therefore,
\[
\liminf_{\tau\to\infty}\tau^{-d}N(\tau;q,\vr)\ge\frac{\omega_d}{(2\pi)^d(m+\eps)^d}\int_\Gamma\vr^d\,ds .
\]
The result follows letting $\delta\to0$ and $\eps\to0$.
\end{proof}

\begin{remark}\label{r:hormander}
If $g$, $\Gamma$ and $\vr>0$ are smooth, the remainder in Weyl's law is $O(\tau^{d-1})$. In fact, $\vr^{-1/2}\DN\vr^{-1/2}$ is an elliptic pseudodifferential operator of order one with principal symbol $\abs\xi/\vr$, and its eigenvalues are the $\eta_k$. By H\"ormander's theorem \cite{Ho},
\[
\#\{k:\eta_k\le\tau\}=\frac{\omega_d}{(2\pi)^d}\,\tau^d\int_\Gamma\vr^d\,ds+O(\tau^{d-1}).
\]
Since $\abs{\lambda_k-2\eta_k}\le C$, the same is true for $\lambda_k$, with the constant $\omega_d(4\pi)^{-d}$. This formula was stated in \cite{Liu12}.
\end{remark}

\begin{remark}
For domains of $\R^n$, Rozenblum \cite{Ro} proved Weyl's law for the weighted harmonic problem when $\Gamma$ is Lipschitz and $\vr\in L^d(\Gamma)$ if $d>1$, or $\vr\in L\log L(\Gamma)$ if $d=1$ (in \cite{Ro} it is assumed that $\Gamma$ is connected). His theorem holds for elliptic operators in divergence form with continuous coefficients, so it also covers the Laplacian of a Lipschitz metric on a domain of $\R^n$. So, under \eqref{A}, for domains of $\R^n$ one can deduce Corollary~\ref{c:weyl} from Theorem~\ref{t:main} and \cite{Ro}, and for $d>1$ this includes the limit case $p=d$. Indeed, $H^{1/2}(\Gamma)\subset L^{2d/(d-1)}(\Gamma)$, so $\int_\Gamma\vr w^2\le C\norm\vr_{L^d}\hnorm w^2$. Since $\vr$ is the sum of a bounded function and a function with small norm in $L^d(\Gamma)$, the form $\int_\Gamma\vr w^2$ is still compact on $H^{1/2}(\Gamma)$. Let $\kappa>0$ and $0<\eps<1$. By Theorem~\ref{t:main} and the compact embedding of $H^{1/2}(\Gamma)$ in $L^2(\Gamma)$,
\[
(2-\eps)\ip{(\DN+\kappa)w}w\le q(w)\le(2+\eps)\ip{(\DN+\kappa)w}w
\]
on a subspace of finite codimension. The restriction to this subspace changes the counting functions by a bounded amount, and the constant $\kappa$ does not affect the asymptotics in \cite{Ro}. We have preferred to give a self-contained proof, that is elementary for $p>d$.
\end{remark}

\begin{remark}
Corollary~\ref{c:weyl} can also be deduced from the smooth case \cite{Ko,BS82} by approximation. By \eqref{qcoer}, \eqref{sub} and Lemma~\ref{l:cwikel} we can assume that $\vr$ is continuous and positive. Let $\Omega_j$ be smooth domains and $\Phi_j:\overline\Omega_j\to\overline\Omega$ diffeomorphisms, bounded in $C^{1,1}$, that converge to the identity in $C^1$. Let $g_j$ be smooth metrics on $\overline\Omega_j$, bounded in the Lipschitz norm, such that $g_j-\Phi_j^*g\to0$ uniformly. For $v\in H^2(\Omega_j)\cap H^1_0(\Omega_j)$,
\[
\norm{\Delta_{\Phi_j^*g}v-\Delta_{g_j}v}\le\eps_j\norm v_{H^2(\Omega_j)}+C\norm{\nabla v},\qquad\eps_j\to0,
\]
and $\norm{\nabla v}\le\eps_j\norm v_{H^2(\Omega_j)}$ on a subspace of finite codimension. Since $\norm v_{H^2(\Omega_j)}\le C\norm{\Delta_{g_j}v}$ with $C$ independent of $j$, on that subspace the forms $\int\abs{\Delta u}^2$ of the two problems differ at most by a factor $1+O(\eps_j)$. The same holds for the forms on the boundary, if $\vr\circ\Phi_j$ is replaced by a smooth function close to it. So \eqref{weyl} passes to the limit. Observe, however, that this argument gives no information on $\lambda_k-2\eta_k$.
\end{remark}

\section{The operators \texorpdfstring{$\Delta^m$}{Delta m}}\label{sec:poli}

In this section we prove Proposition~\ref{p:near} and Theorem~\ref{t:poli}. We assume that $g$ is smooth and $\Gamma$ is of class $C^{1,1}$, and we fix $m\ge2$. We denote by $\nabla^i$ the covariant derivatives, and we write
\[
a(u,v)=\int_\Omega D^mu\cdot D^mv .
\]
The scheme of the proof is the same as in the previous sections, with the function $u=\frac{\sigma^{m-1}}{(m-1)!}Pw$ suggested by the half-space. However, there are two new difficulties. First, derivatives of $\sigma$ up to order $2m$ appear, and $\sigma$ cannot be smooth up to the boundary. In order to overcome this difficulty, we construct a function $\sigma$ that is smooth in $\Omega$ and whose derivatives are controlled near $\Gamma$ in terms of Carleson measures. Second, the argument of Proposition~\ref{p:upper} would only give the error $C\norm w^2\ell(w)^{1/2}$ (see Remark~\ref{r:log}). To obtain $C\norm w^2$ we integrate by parts in the critical term, in Lemma~\ref{l:cross}.

\subsection{Classes of coefficients}
We say that a measure $\mu$ in $\Omega$ is a Carleson measure if $\mu(B(z,r)\cap\Omega)\le Cr^{n-1}$ for every $z\in\Gamma$ and $r>0$. Let $\sigma\in C^\infty(\Omega)$ be a positive function comparable with the distance to $\Gamma$. We define
\begin{align*}
\cA&=\{\alpha\in C^\infty(\Omega):\ \sigma^j\abs{\nabla^j\alpha}\le C_j\ \text{ for every }j\ge0\},\\
\cB&=\{\beta\in\cA:\ \sigma^{-1}\abs{\sigma^j\nabla^j\beta}^2dx\ \text{ is a Carleson measure for every }j\ge0\},\\
\cA_0&=\{\alpha\in\cA:\ \sigma\nabla\alpha\in\cB\}.
\end{align*}
We use the same notation for tensors. Observe that, if $\nabla\sigma\in\cA$, then $\cA$ is an algebra, $\cB$ is an ideal of $\cA$, $\sigma\cA\subset\cB$ and $\sigma\nabla\cB\subset\cB$. So $\cA_0$ is an algebra that contains $\cB$. Moreover, if $\alpha\in\cA_0$ and $\abs\alpha\ge c>0$, then $1/\alpha\in\cA_0$.

\begin{lemma}\label{l:sigma}
There is a function $\sigma\in C^\infty(\Omega)\cap C^{1,1}(\overline\Omega)$, positive in $\Omega$ and comparable with the distance to $\Gamma$, with $\sigma=0$ and $\nabla\sigma=\nu$ on $\Gamma$, such that $\nabla\sigma,\nabla^2\sigma\in\cA_0$ and, near $\Gamma$,
\[
\abs{\nabla\sigma}^2=1+\sigma r\qquad\text{with }r\in\cA_0 .
\]
\end{lemma}
\begin{proof}
We begin with the local construction. In a smooth chart, let $\Omega=\{x_n>f(x')\}$, where $f\in C^{1,1}$ has compact support, and let $F(x',t)=t+(\phi_{ct}*f)(x')$, where $\phi_t$ is an even mollifier at scale $t$ and $c$ is so small that $\frac12\le\partial_tF\le\frac32$. Then $G(x',t)=(x',F(x',t))$ is a bi-Lipschitz map from $\{t>0\}$ onto $\Omega$.

If $p$ is a polynomial of degree at most $2$, then $\phi_{ct}*p$ is a polynomial in $(x',t)$ of degree at most $2$. So the kernel of $\nabla^k(\phi_{ct}*\cdot)$ annihilates the polynomials of degree at most $1$ if $k\ge2$, and those of degree at most $2$ if $k\ge3$. Integrating by parts twice,
\[
\nabla^k(\phi_{ct}*f)=t^{2-k}\sum_{\abs\alpha=2}(\psi_{k,\alpha})_t*\partial^\alpha f,\qquad\psi_{k,\alpha}\in C^\infty_c,\qquad\int\psi_{k,\alpha}=0\ \text{ if }k\ge3 .
\]
Since $\partial^\alpha f\in L^\infty$, for $k\ge3$ the measures $\abs{(\psi_{k,\alpha})_t*\partial^\alpha f}^2dx'\,dt/t$ are Carleson measures, see \cite[Chapter~IV]{St}.

Now let $\tau=t\circ G^{-1}$. Each derivative $\nabla^k\tau\circ G$, $k\ge2$, is a sum of products of a bounded function and factors $\nabla^{j_i}F$ with $j_i\ge2$ and $\sum(j_i-1)=k-1$. If there are $N$ factors, the product is $O(t^{N-k+1})$. Therefore $\nabla\tau$ and $\nabla^2\tau$ are bounded, and for $k\ge3$ we have $\tau^{k-2}\nabla^k\tau\in\cB$. In fact, for $N=1$ this follows from the previous paragraph, and for $N\ge2$ there is an additional factor $\tau$.

We glue these functions with a smooth partition of unity, $\tau=\sum\chi_i\tau_i$. The new terms have at least one additional factor $\tau$, so the same conclusions hold, and $\dn\tau>0$ on $\Gamma$. Near $\Gamma$ let $b=\abs{\nabla\tau}^{-1}$ and $\sigma=b\tau$, and extend $\sigma$ to $\Omega$ as a smooth positive function. Let $\cP$ be the algebra generated by the smooth functions of $M$, $\tau$, $\nabla\tau$, $b$ and $\tau^{k-2}\nabla^k\tau$, $k\ge2$. By the previous discussion $\tau\nabla\cP\subset\cB$, and so $\cP\subset\cA_0$. The functions $\nabla b=-b^3\,\nabla^2\tau\nabla\tau$ and $\tau\nabla^2b$ belong to $\cP$, and then the same holds for $\nabla\sigma$ and $\nabla^2\sigma$. Finally, from $\nabla\sigma=b\nabla\tau+\tau\nabla b$ we obtain
\[
\abs{\nabla\sigma}^2-1=\tau\bigl(2b\,\nabla\tau\cdot\nabla b+\tau\abs{\nabla b}^2\bigr)=\sigma r,\qquad r=b^{-1}\bigl(2b\,\nabla\tau\cdot\nabla b+\tau\abs{\nabla b}^2\bigr)\in\cP .\qedhere
\]
\end{proof}

From now on, $\sigma$ is the function given by Lemma~\ref{l:sigma}. Away from $\Gamma$ we define $r=(\abs{\nabla\sigma}^2-1)/\sigma$, that is smooth there. So $r\in\cA_0$ and the identity $\abs{\nabla\sigma}^2=1+\sigma r$ holds in the whole $\Omega$. The estimates below are relevant only near $\Gamma$, since in compact subsets of $\Omega$ everything is bounded by $\norm{Pw}\le C\norm w$ and interior regularity. We will use that
\begin{equation}\label{count}
\nabla^j(\sigma^k)\in\sigma^{k-j}\cA_0\ \text{ if }j\le k,\qquad\nabla^j(\sigma^k)\in\sigma^{k-j+1}\cA_0\ \text{ if }j>k .
\end{equation}
In fact, $\sigma^{i-2}\nabla^i\sigma\in\cA_0$ for $i\ge2$, and if $j>k$ at least one of the factors $\sigma$ is differentiated twice.

\subsection{Estimates for the derivatives of the harmonic extension}

\begin{lemma}\label{l:Wi}
Let $w\in H^{1/2}(\Gamma)$ and $W=Pw$.
\begin{enumerate}
\item $\int_\Omega\sigma^{2i}\abs{\nabla^iW}^2\le C\norm W^2\le C\norm w^2$ for $i\ge0$, and $\int_\Omega\sigma^{2i-1}\abs{\nabla^iW}^2\le C\norm w^2$ for $i\ge1$.
\item $\int_\Omega\sigma^{2i-2}\abs{\nabla^iW}^2\le C\,\DN(w)$ for $i\ge1$.
\item $\int_\Omega\sigma^{-1}\beta^2W^2\le C_\beta\norm w^2$ for $\beta\in\cB$.
\end{enumerate}
\end{lemma}
\begin{proof}
For $i\le1$, (i) and (ii) are \eqref{Pbound} and \eqref{w1}. The other cases follow from these ones by interior estimates in balls of radius $c\,\sigma(x)$. In fact, if we rescale these balls to radius one, the coefficients of the equation $\Delta W=0$ are bounded in $C^k$ for every $k$.

In order to prove (iii), let $W^*$ be the nontangential maximal function of $W$. By Carleson's embedding theorem it is enough to show that $\norm{W^*}\le C\norm w$. In the Euclidean case this is a result of Dahlberg \cite{Dahl,Dahl2}, that holds even in Lipschitz domains. In our case we can argue as follows. Assume first that $n\ge3$. The Dirichlet heat kernel of $\Omega$ is bounded by $Ct^{-n/2}e^{-d(x,y)^2/Ct}$ and it decays exponentially as $t\to\infty$, so the Green function satisfies $0\le G(x,y)\le C\,d(x,y)^{2-n}$. Since $G$ vanishes on the boundary, the boundary gradient estimates for harmonic functions in $C^{1,1}$ domains, at scale $d(x,y)$, applied in each variable, give $G(x,y)\le C\sigma(x)\sigma(y)\,d(x,y)^{-n}$. See also \cite{GW}. Therefore the Poisson kernel satisfies
\begin{equation}\label{poisson}
0\le P(x,y)\le C\,\frac{\sigma(x)}{d(x,y)^n},\qquad x\in\Omega,\ y\in\Gamma .
\end{equation}
If $n=2$, we apply this estimate in $\Omega\times\Sp^1$ to functions that do not depend on the new variable, and we obtain \eqref{poisson} integrating in that variable. From \eqref{poisson} it follows that $W^*$ is bounded by a multiple of the Hardy--Littlewood maximal function of $w$ in $\Gamma$, and the result follows.
\end{proof}

Let us introduce some notation. For $k\in\mathbb Z$, we denote by $\cE_k$ the set of finite sums $\sum_{i\ge0}\sigma^{i-k}\alpha_i\cdot\nabla^iW$ with $\alpha_i\in\cA$, and by $\cE_k^+$ the set of those sums where only terms with $i\ge1$ appear. Then
\[
\nabla\cE_k\subset\cE_{k+1},\qquad\nabla\cE_k^+\subset\cE_{k+1}^+,\qquad\sigma\cE_k=\cE_{k-1}\subset\cE_k .
\]
By Lemma~\ref{l:Wi}, the functions in $\cE_0$ belong to $L^2(\Omega)$ with norm bounded by $C\norm W\le C\norm w$, and those in $\cE_1^+$ belong to $L^2(\Omega)$ with norm bounded by $C\DN(w)^{1/2}$. Moreover,
\begin{equation}\label{prod}
\int_\Omega\sigma^{b+c-1}\abs F\,\abs{F'}\le C\norm w^2\qquad\text{if }F\in\cE_b^+\text{ and }F'\in\cE_c^+ .
\end{equation}

Let $T=\nabla\sigma\cdot\nabla$ and $X_i=T^iW$. Then $X_i\in\cE_i^+$ for $i\ge1$. The next step is the only place where the curvature of $g$ appears. By Bochner's formula,
\begin{equation}\label{comm}
[\Delta,T]F=2\,\ip{\nabla^2\sigma}{\nabla^2F}+\ip{\nabla\Delta\sigma}{\nabla F}+2\,\Ric(\nabla\sigma,\nabla F).
\end{equation}
Since $\nabla^2\sigma\in\cA$, the operator $[\Delta,T]$ maps $\cE_k^+$ into $\cE_{k+2}^+$. As $\Delta W=0$, writing $\Delta X_i=\sum_{l=0}^{i-1}T^l[\Delta,T]T^{i-1-l}W$ we obtain
\begin{equation}\label{lapX}
\Delta X_i\in\cE_{i+1}^+\qquad\text{for }i\ge0 .
\end{equation}
Observe that this is one order better than what one gets by counting derivatives.

In the next lemmas we integrate divergences over $\Omega$. There are no boundary terms. In fact, we can multiply the fields by $\theta(\sigma/\eps)$, where $\theta$ is a smooth function that vanishes near $0$ and is equal to $1$ in $[1,\infty)$. The terms with $\theta'$ are bounded by the integral over $\{\sigma\le\eps\}$ of a fixed integrable function, by Lemma~\ref{l:Wi}, and they tend to zero.

\begin{lemma}\label{l:J}
For $b,c\ge1$,
\[
J(b,c):=\int_\Omega\sigma^{b+c-2}X_bX_c=(-1)^{b+c}\,\frac{(b+c-2)!}{2^{\,b+c-1}}\,\DN(w)+O(\norm w^2),
\]
and for $i\ge0$, $l\ge1$,
\begin{equation}\label{gradX}
\int_\Omega\sigma^{i+l}\,\nabla X_i\cdot\nabla X_l=-(i+l)\,J(i+1,l)+O(\norm w^2).
\end{equation}
\end{lemma}
\begin{proof}
We integrate the divergences of the vector fields
\[
\sigma^{b+c-1}X_bX_c\nabla\sigma\qquad\text{and}\qquad\sigma^{b+c}(X_c\nabla X_b-X_b\nabla X_c).
\]
Using $\abs{\nabla\sigma}^2=1+\sigma r$ and \eqref{prod}, from the first field we get
\[
J(b+1,c)+J(b,c+1)=-(b+c-1)J(b,c)+O(\norm w^2),
\]
and from the second one, by \eqref{lapX} and \eqref{prod},
\[
(b+c)\bigl(J(b+1,c)-J(b,c+1)\bigr)=\int_\Omega\sigma^{b+c}(X_b\Delta X_c-X_c\Delta X_b)=O(\norm w^2).
\]
Hence $J(b+1,c)$ and $J(b,c+1)$ are both equal to $-\frac{b+c-1}2J(b,c)+O(\norm w^2)$. Since $J(1,1)=\frac12\DN(w)+O(\norm w^2)$ by \eqref{w2}, the first formula follows by induction. For \eqref{gradX} we integrate the divergence of $\sigma^{i+l}X_l\nabla X_i$, and we use again \eqref{lapX} and \eqref{prod}.
\end{proof}

\begin{lemma}\label{l:cross}
If $h\in\cA_0$ and $i\ge1$, then
\[
\int_\Omega h\,\sigma^{i-1}X_i\,W=O(\norm w^2).
\]
\end{lemma}
\begin{proof}
We integrate the divergence of $\sigma^i\,h\,W\,\nabla X_{i-1}$. Since $\nabla\sigma\cdot\nabla X_{i-1}=X_i$,
\[
i\int_\Omega h\,\sigma^{i-1}X_iW=-\int_\Omega\sigma^i\bigl(W\,\nabla h\cdot\nabla X_{i-1}+h\,\nabla W\cdot\nabla X_{i-1}+h\,W\Delta X_{i-1}\bigr).
\]
We have $\nabla X_{i-1}\in\cE_i^+$. The second term on the right-hand side is $O(\norm w^2)$ by \eqref{prod}. In the third one, $\sigma^i\Delta X_{i-1}\in\cE_0^+$ by \eqref{lapX}, so it is bounded by $C\norm W^2$. In the first one, $\beta=\sigma\nabla h\in\cB$, and by Lemma~\ref{l:Wi}(iii) and \eqref{prod}
\[
\int_\Omega\sigma^{i-1}\abs{\beta W}\,\abs{\nabla X_{i-1}}\le\Bigl(\int_\Omega\sigma^{-1}\abs\beta^2W^2\Bigr)^{1/2}\Bigl(\int_\Omega\sigma^{2i-1}\abs{\nabla X_{i-1}}^2\Bigr)^{1/2}\le C\norm w^2 .\qedhere
\]
\end{proof}

\begin{lemma}\label{l:lap}
For $k,l\ge0$,
\[
\Delta^l(\sigma^kW)-\sum_i\binom li2^i\,\frac{k!}{(k-2l+i)!}\,\sigma^{k-2l+i}X_i\in\cE_{2l-k-1},
\]
where the sum is over the indices $0\le i\le l$ with $k-2l+i\ge0$.
\end{lemma}
\begin{proof}
We have
\[
\Delta(\sigma^kX_i)=k(k-1)\sigma^{k-2}\abs{\nabla\sigma}^2X_i+2k\sigma^{k-1}X_{i+1}+k\sigma^{k-1}\Delta\sigma\,X_i+\sigma^k\Delta X_i .
\]
By \eqref{lapX} and $\abs{\nabla\sigma}^2=1+\sigma r$, this is equal to $k(k-1)\sigma^{k-2}X_i+2k\sigma^{k-1}X_{i+1}$ plus an element of $\cE_{i-k+1}$. Now we iterate, using that $\Delta\cE_j\subset\cE_{j+2}$. The coefficients are those of $(\partial_z^2+2\partial_zT)^l$ applied to $z^k$.
\end{proof}

The coefficients that appear in Lemma~\ref{l:lap} do not depend on $W$. Taking $W=1$ we see that the coefficient of $W$, without derivatives, in $\Delta^l(\sigma^kW)$ is $\Delta^l\sigma^k$.

\subsection{Proof of Proposition \ref{p:near}}
We will use that
\begin{equation}\label{garding}
\norm\varphi_{H^m(\Omega)}^2\le C\,a(\varphi,\varphi)\qquad\text{for every }\varphi\in H^m_0(\Omega).
\end{equation}
In fact, by G\r{a}rding's inequality and compactness it is enough to show that $D^m\varphi=0$ implies $\varphi=0$. If $m=2j$, then $0=\int_\Omega\Delta^j\varphi\,\varphi=\pm\int_\Omega\abs{D^j\varphi}^2$, and we have reduced $m$ to $j$. If $m=2j+1$ with $j\ge1$, then $\Delta^j\varphi$ is constant and has zero trace, so it vanishes, and we continue in the same way. At the end we get $\nabla\varphi=0$, and so $\varphi=0$.

Let $w\in H^{1/2}(\Gamma)$, $W=Pw$ and $u=\sigma^{m-1}W/(m-1)!$.

\emph{Step 1: $u\in V_m$ and $\dn^{m-1}u=w$.} By \eqref{count}, $\nabla^mu\in\cE_1^++\cE_0\subset L^2(\Omega)$, and $\nabla^ju\in\cE_{j-m+1}\subset L^2(\Omega)$ for $j<m$. If $j\le m-2$, we also have $\sigma^{-1}\nabla^ju\in\cE_0\subset L^2(\Omega)$. Recall that a function $v\in H^1(\Omega)$ with $v/\sigma\in L^2(\Omega)$ belongs to $H^1_0(\Omega)$. Therefore $u\in H^{m-1}_0(\Omega)$. In the same way, $v=\nabla^{m-1}u-(\nabla\sigma)^{\otimes(m-1)}W$ belongs to $H^1(\Omega)$ and $v/\sigma\in\cE_1^++\cE_0\subset L^2(\Omega)$. Hence the trace of $\nabla^{m-1}u$ is $w\,\nu^{\otimes(m-1)}$.

In particular $\dn^{m-1}:V_m\to H^{1/2}(\Gamma)$ is onto and, by \eqref{garding}, the minimum in \eqref{qm} is attained.

\emph{Step 2: $u$ is almost polyharmonic.} In Lemma~\ref{l:lap} with $l=m$ and $k=m-1$ all the exponents $k-2l+i=i-m-1$ are negative. So there are no principal terms, and $\Delta^mu\in\cE_m$. That is, $\sigma^m\Delta^mu\in\cE_0$. Then, for $\varphi\in C^\infty_c(\Omega)$, by Hardy's inequality and \eqref{garding},
\[
\abs{a(u,\varphi)}=\Bigl|\int_\Omega\Delta^mu\,\varphi\Bigr|\le\norm{\sigma^m\Delta^mu}\,\norm{\sigma^{-m}\varphi}\le C\norm W\,\norm\varphi_{H^m(\Omega)}\le C\norm W\,a(\varphi,\varphi)^{1/2}.
\]
Since the functions that are admissible in \eqref{qm} are $u-\varphi$ with $\varphi\in H^m_0(\Omega)$, we have
\[
a(u,u)-q_m(w)=\sup_{0\ne\varphi\in H^m_0(\Omega)}\frac{a(u,\varphi)^2}{a(\varphi,\varphi)}\le C\norm W^2,
\]
and the proof is complete.\qed

\subsection{The factor \texorpdfstring{$m$}{m}}
\begin{lemma}\label{l:binom}
For every $j\ge1$,
\begin{equation}\label{binom}
\sum_{i,l=1}^j(-1)^{i+l}\binom ji\binom jl\binom{i+l-2}{i-1}=j .
\end{equation}
\end{lemma}
\begin{proof}
For fixed $i$, $1\le i\le j$, the function $p(l)=\binom{l+i-2}{i-1}=\frac{l(l+1)\cdots(l+i-2)}{(i-1)!}$ is a polynomial of degree $i-1<j$. Hence $\sum_{l=0}^j(-1)^l\binom jl\,p(l)=0$, and $\sum_{l=1}^j(-1)^l\binom jl\,p(l)=-p(0)$. This is $-1$ if $i=1$ and $0$ if $i\ge2$. The double sum is therefore $(-1)\binom j1(-1)=j$.
\end{proof}

Let
\begin{equation}\label{Theta}
\Theta=\sum_{i=1}^j\binom ji\frac{2^i}{(i-1)!}\,\sigma^{i-1}X_i\ \ (m=2j),\qquad\Theta=\nabla\sum_{i=0}^j\binom ji\frac{2^i}{i!}\,\sigma^iX_i\ \ (m=2j+1).
\end{equation}

\begin{proposition}\label{p:kappa}
$\int_\Omega\abs\Theta^2=m\,\DN(w)+O(\norm w^2)$.
\end{proposition}
\begin{proof}
We compute modulo $O(\norm w^2)$, and we normalize $\DN(w)=1$; this is possible because all the main terms are multiples of $\DN(w)$, and if $\DN(w)=0$ there is nothing to compute. By Lemma~\ref{l:J},
\begin{equation}\label{JJ}
\frac{2^{i+l}}{(i-1)!\,(l-1)!}\,J(i,l)=2\,(-1)^{i+l}\binom{i+l-2}{i-1}.
\end{equation}
If $m=2j$, then $\int\abs\Theta^2=2\sum_{i,l=1}^j(-1)^{i+l}\binom ji\binom jl\binom{i+l-2}{i-1}=2j$, by \eqref{binom}. If $m=2j+1$ we need the integrals
\[
\int_\Omega\nabla(\sigma^iX_i)\cdot\nabla(\sigma^lX_l)=\int_\Omega\sigma^{i+l}\,\nabla X_i\cdot\nabla X_l+i\,J(i,l+1)+l\,J(i+1,l)+i\,l\,J(i,l),
\]
where the terms with a factor $i=0$ or $l=0$ are not present. For $i=l=0$ the value is $1$. If $i+l\ge1$, by \eqref{gradX} the first integral on the right-hand side is $-(i+l)J(i+1,l)$ or, if $l=0$, $-i\,J(1,i)$. Since $J(b,c)$ depends only on $b+c$, the first three terms cancel, and we are left with $i\,l\,J(i,l)$. Therefore, by \eqref{JJ} and \eqref{binom},
\[
\int_\Omega\abs\Theta^2=1+\sum_{i,l=1}^j\binom ji\binom jl\frac{2^{i+l}}{(i-1)!\,(l-1)!}J(i,l)=1+2j .\qedhere
\]
\end{proof}

In the half-space, with $\sigma=t$, there are no errors, and this is another proof of Proposition~\ref{p:half}(i).

\subsection{Proof of Theorem \ref{t:poli}}
By Proposition~\ref{p:near} and $\norm W\le C\norm w$, in order to prove \eqref{poli} it is enough to show that $a(u,u)=m\DN(w)+O(\norm w^2)$.

\emph{Step 1: decomposition of $D^mu$.} We claim that
\begin{equation}\label{decomp}
D^mu=\Theta+h\,W\,\omega+\beta\,W+R,\qquad h\in\cA_0,\quad\beta\in\cB,\quad R\in\cE_0^+,
\end{equation}
where $\omega=1$ and $\beta=0$ if $m$ is even, and $\omega=\nabla\sigma$ if $m$ is odd.

If $m=2j$, we use Lemma~\ref{l:lap} with $l=j$ and $k=m-1$. The principal part is $\Theta$, and it has no term with $i=0$. The remainder is in $\cE_0$, and in it the coefficient of $W$ is $h=\Delta^j\sigma^{2j-1}/(2j-1)!$, that belongs to $\cA_0$ by \eqref{count}. For $m=2$ this is $h=\Delta\sigma$.

If $m=2j+1$, the same lemma gives $\Delta^ju=\sum_{i=0}^j\binom ji\frac{2^i}{i!}\sigma^iX_i$ plus an element of $\cE_{-1}$. The coefficient of $W$ is $\Delta^j\sigma^{2j}/(2j)!=1+\sigma h$ with $h\in\cA_0$, because $\abs{\nabla\sigma}^{2j}-1\in\sigma\cA_0$ by Lemma~\ref{l:sigma}, and all the other terms contain a derivative of $\sigma$ of order at least two. So the remainder is $\sigma hW+R'$ with $R'\in\cE_{-1}^+$. Taking the gradient we get \eqref{decomp} with $\beta=\sigma\nabla h$ and $R=\sigma h\nabla W+\nabla R'$.

\emph{Step 2: the energy of $u$.} We have $\Theta\in\cE_1^+$. The functions $hW\omega$, $\beta W$ and $R$ are bounded in $L^2(\Omega)$ by $C\norm w$, so we only have to estimate their products with $\Theta$. By \eqref{prod}, $\int_\Omega\abs\Theta\abs R=O(\norm w^2)$. By \eqref{prod} and Lemma~\ref{l:Wi}(iii),
\[
\int_\Omega\abs\Theta\,\abs{\beta W}\le\Bigl(\int_\Omega\sigma\abs\Theta^2\Bigr)^{1/2}\Bigl(\int_\Omega\sigma^{-1}\abs\beta^2W^2\Bigr)^{1/2}\le C\norm w^2 .
\]
Finally, $\int_\Omega\Theta\cdot hW\omega=O(\norm w^2)$ by Lemma~\ref{l:cross}. In fact, if $m$ is even, $\Theta$ is a combination of the functions $\sigma^{i-1}X_i$ with $i\ge1$. If $m$ is odd, $\nabla\sigma\cdot\nabla(\sigma^iX_i)=i\,\abs{\nabla\sigma}^2\sigma^{i-1}X_i+\sigma^iX_{i+1}$, and $h\abs{\nabla\sigma}^2\in\cA_0$. Hence $a(u,u)=\int_\Omega\abs\Theta^2+O(\norm w^2)$, and \eqref{poli} follows from Proposition~\ref{p:kappa}.

\emph{Step 3: the eigenvalues.} Let us see that
\begin{equation}\label{qmcoer}
q_m(w)\ge c\,\hnorm w^2 .
\end{equation}
By \eqref{poli} and the compactness of the embedding of $H^{1/2}(\Gamma)$ in $L^2(\Gamma)$, it is enough to show that $q_m(w)=0$ implies $w=0$. In this case the minimizer $U\in V_m$ satisfies $D^mU=0$. If $m=2j$, then $\Delta^jU=0$ and $U\in H^j_0(\Omega)$, so $U=0$. If $m=2j+1$, then $\Delta^jU$ is constant, and this constant is zero because $\int_\Omega\Delta^jU=-\int_\Gamma\dn\Delta^{j-1}U\,ds=0$. So again $U=0$ and $w=0$.

By \eqref{qmcoer}, the eigenvalues $\lm k$ are the min--max values of $q_m(w)/\int_\Gamma\vr w^2$. If $\vr\ge\vr_0>0$, then by \eqref{poli} this quotient and $m\DN(w)/\int_\Gamma\vr w^2$ differ at most by $C/\vr_0$, and (i) follows. Finally, (ii) is a consequence of Proposition~\ref{p:weylq}.\qed

\begin{remark}\label{r:log}
If we only use that $h$ and $\beta$ are bounded, then Lemma~\ref{l:cross} and Carleson measures are not needed. In this case we estimate $\int_\Omega\abs\Theta\,\abs W$ as in the proof of Proposition~\ref{p:upper}, using \eqref{w3}, and we obtain
\[
\abs{q_m(w)-m\DN(w)}\le C\norm w^2\,\ell(w)^{1/2}.
\]
This is enough to obtain Weyl's law, and it gives $\lm k=m\eta_k+O(\log^{1/2}(2+\eta_k))$ when $\vr\ge\vr_0>0$.
\end{remark}

\subsection{The ball}
We finish this section with the case of the ball, where the eigenvalues can be computed explicitly.

\begin{proposition}\label{p:ball}
Let $\Omega$ be the unit ball of $\R^n$ and $\vr=1$. If $W$ is a homogeneous harmonic polynomial of degree $k$, then $u=(1-\abs x^2)^{m-1}W$ is an eigenfunction of \eqref{prob}, with eigenvalue
\begin{equation}\label{ball}
\lambda=m\,k+\frac{m(m+n-2)}2\ \ (m\text{ even}),\qquad\lambda=m\,k+\frac{(m-1)(m+n-1)}2\ \ (m\text{ odd}).
\end{equation}
\end{proposition}
\begin{proof}
Let $z=1-\abs x^2$ and $b=\frac n2+k$. For a function $f$ of one variable, a direct computation gives
\[
\Delta\bigl(f(z)W\bigr)=(\cL f)(z)\,W,\qquad\cL f=4\bigl((1-z)f''-bf'\bigr).
\]
In particular
\[
\cL z^p=4p(p-1)z^{p-2}-4p(p-1+b)z^{p-1}.
\]
So $\cL$ maps polynomials of degree at most $p$ into polynomials of degree at most $p-1$, and $\Delta^mu=0$. Moreover, $u$ vanishes on $\Gamma$ together with its normal derivatives up to order $m-2$, and $\dn^{m-1}u=2^{m-1}(m-1)!\,W$ on $\Gamma$, since $z=2(1-\abs x)+O((1-\abs x)^2)$.

Let $m=2j$. In order to obtain the value of $\cL^jz^{2j-1}$ at $z=0$, the exponent has to decrease by two units $j-1$ times and by one unit only once. Adding over the position of the latter,
\[
(\cL^jz^{2j-1})(0)=-4^j(2j-1)!\sum_{i=0}^{j-1}(2j-2-2i+b)=-4^j(2j-1)!\,j(j-1+b).
\]
Therefore $\lambda=-\Delta^ju/\dn^{2j-1}u=2j(j-1+b)$, and this is \eqref{ball}.

Let now $m=2j+1$. In the same way,
\[
(\cL^jz^{2j})(z)=4^j(2j)!\bigl(1-j(j+b)z\bigr)+O(z^2).
\]
Since $\dn z=2$ and $\dn W=-kW$ on $\Gamma$, we get
\[
\lambda=-\frac{\dn\Delta^ju}{\dn^{2j}u}=k+2j(j+b),
\]
that is again \eqref{ball}.
\end{proof}

The corresponding eigenvalue of \eqref{hs} is $\eta=k$, and so $\lambda-m\eta$ is a positive constant. Hence the bounds $O(1)$ in Theorems~\ref{t:main} and~\ref{t:poli} cannot be improved to $o(1)$. This computation will also be used in Section~\ref{sec:second}.

\section{The weights of Caffarelli and Silvestre}\label{sec:cs}

In this section we prove Theorems~\ref{t:cs} and~\ref{t:csw}. We assume that $g$, $\Gamma$ and $\sigma$ are smooth, $0<s<1$ and $a=1-2s$, so that $-1<a<1$. We recall that $\sigma>0$ in $\Omega$, and $\sigma=0$, $\nabla\sigma=\nu$ on $\Gamma$. The constants $C$ may depend also on $\sigma$ and $s$.

\subsection{Weighted spaces}
We denote by $H^1(\Omega,\sigma^{\pm a})$ the space of functions with $\int_\Omega\sigma^{\pm a}(v^2+\abs{\nabla v}^2)<\infty$, and by $H^1_0(\Omega,\sigma^{\pm a})$ the closure of $C^\infty_c(\Omega)$ in this space. The weights $\sigma^{\pm a}$ belong to the Muckenhoupt class $A_2$, and so the general theory of \cite{FKS} applies. The space of traces of $H^1(\Omega,\sigma^a)$ is $H^s(\Gamma)$, see \cite{Ne}. So, given $w\in H^s(\Gamma)$ there is a unique $W\in H^1(\Omega,\sigma^a)$ with trace $w$ such that
\begin{equation}\label{weakW}
\int_\Omega\sigma^a\,\nabla W\cdot\nabla\eta=0\qquad\text{for every }\eta\in H^1_0(\Omega,\sigma^a),
\end{equation}
and $\DN_s(w)+\norm w^2$ is equivalent to the square of the norm of $H^s(\Gamma)$. Moreover, $W$ is smooth in $\Omega$ and
\begin{equation}\label{sigmaLap}
\sigma\Delta W=-a\,\partial W .
\end{equation}

\begin{lemma}\label{l:poinc}
For every $\varphi\in C^\infty_c(\Omega)$,
\[
\int_\Omega\sigma^{-a}\varphi^2\le C\int_\Omega\sigma^{-a}\abs{\nabla\varphi}^2 .
\]
\end{lemma}
\begin{proof}
Let $I=\int_\Omega\sigma^{-a}\abs{\nabla\varphi}^2$. We integrate the divergence of $\sigma^{-a-1}\varphi^2\nabla\sigma$ and we obtain
\[
(1+a)\int_\Omega\sigma^{-a-2}\abs{\nabla\sigma}^2\varphi^2=2\int_\Omega\sigma^{-a-1}\varphi\,\partial\varphi+\int_\Omega\sigma^{-a-1}\Delta\sigma\,\varphi^2 .
\]
By \eqref{grad} and Young's inequality, there is $\delta>0$ such that
\begin{equation}\label{hardy1}
\int_\Omega\sigma^{-a-2}\varphi^2\le C\,I+C\int_{\{\sigma>\delta\}}\varphi^2 .
\end{equation}
For the last term, observe that
\[
\int_\Omega\abs\varphi\le C\int_\Omega\abs{\nabla\varphi}\le C\Bigl(\int_\Omega\sigma^a\Bigr)^{1/2}I^{1/2}\le C\,I^{1/2},
\]
by Poincar\'e's inequality in $W^{1,1}_0(\Omega)$ and because $a>-1$. In a smooth neighborhood of $\{\sigma\ge\delta\}$ whose closure is contained in $\Omega$, the $L^2$ norm of $\varphi$ is bounded by a multiple of the sum of the $L^2$ norm of $\nabla\varphi$ and the $L^1$ norm of $\varphi$. So the last term in \eqref{hardy1} is bounded by $C\,I$, and the lemma follows.
\end{proof}

Since $a\in(-1,1)$ is arbitrary, the same inequality holds with the weight $\sigma^a$. Now we need an estimate that replaces \eqref{Pbound}.

\begin{lemma}\label{l:Wa}
For every $w\in H^s(\Gamma)$,
\[
\int_\Omega\sigma^aW^2\le C\norm w^2\qquad\text{and}\qquad\int_\Omega\sigma^{2+a}\abs{\nabla W}^2\le C\norm w^2 .
\]
\end{lemma}
\begin{proof}
Taking $\eta=\sigma^2W$ in \eqref{weakW}, we get
\[
\int_\Omega\sigma^{2+a}\abs{\nabla W}^2=-2\int_\Omega\sigma^{1+a}W\,\partial W,
\]
so the second estimate follows from the first one. For the first one we interpolate. By density we can consider bounded functions $w$. By the maximum principle, $\norm W_{L^\infty(\Omega)}\le\norm w_{L^\infty(\Gamma)}$. We claim that
\begin{equation}\label{L1}
\int_\Omega\sigma^a\abs W\le C\int_\Gamma\abs w\,ds .
\end{equation}
Then the lemma follows from the Riesz--Thorin theorem, applied to the operator $w\mapsto W$ from $L^p(\Gamma)$ to $L^p(\Omega,\sigma^a)$ for $p=1$ and $p=\infty$.

By linearity and the maximum principle, it is enough to prove \eqref{L1} for $w\ge0$, and then $W\ge0$. Let $\psi\in H^1_0(\Omega,\sigma^a)$ be the solution of $-\dv(\sigma^a\nabla\psi)=\sigma^a$, that exists by Lemma~\ref{l:poinc}. We have $\psi\ge0$. Let us show that
\begin{equation}\label{barrier}
\psi\le C\sigma^{1-a}\qquad\text{near }\Gamma .
\end{equation}
We consider the function
\[
v=K(\sigma^{1-a}-k\sigma^{2-a})-\frac{\sigma^2}{1+a}.
\]
Since $\sigma^a\nabla\sigma^{1-a}=(1-a)\nabla\sigma$ and $\sigma^a\nabla\sigma^{2-a}=(2-a)\sigma\nabla\sigma$, we have
\[
-\dv(\sigma^a\nabla v)=K\bigl[k(2-a)(\abs{\nabla\sigma}^2+\sigma\Delta\sigma)-(1-a)\Delta\sigma\bigr]+2\sigma^a\Bigl(\abs{\nabla\sigma}^2+\frac{\sigma\Delta\sigma}{1+a}\Bigr).
\]
We choose first $k$ large and then $\delta$ small, so that the bracket is positive and the last term is at least $\sigma^a$ in $\{0<\sigma<\delta\}$. Observe that these choices do not depend on $K\ge1$. Since $1-a<2$, for $\delta$ small and $K$ large we also have $v\ge\frac K4\sigma^{1-a}$ in this set, and $v\ge\psi$ on $\{\sigma=\delta\}$, because $\psi$ is bounded there. By comparison, $\psi\le v$ in $\{0<\sigma<\delta\}$, and \eqref{barrier} is proved.

For $\eps>0$ small, let $\chi_\eps=\min\{1,\sigma^{1-a}/\eps\}$ and $S_\eps=\{\sigma^{1-a}<\eps\}$. Using $W\chi_\eps$ as a test function in the equation of $\psi$, and $\psi\chi_\eps$ in the equation of $W$, and subtracting,
\[
\int_\Omega\sigma^aW\chi_\eps=\int_\Omega\sigma^a(W\nabla\psi-\psi\nabla W)\cdot\nabla\chi_\eps=\frac{1-a}\eps\int_{S_\eps}\partial(\psi W)-\frac{2(1-a)}\eps\int_{S_\eps}\psi\,\partial W,
\]
because $\sigma^a\nabla\chi_\eps=\frac{1-a}\eps\nabla\sigma$ in $S_\eps$. By \eqref{barrier}, $\psi\le C\eps$ in $S_\eps$. So, by the divergence theorem, the first term is bounded by
\[
C\int_{\{\sigma^{1-a}=\eps\}}W\,ds+C\int_{S_\eps}W,
\]
and the second one is bounded by $C\int_{S_\eps}\abs{\nabla W}$. Now, $W\in W^{1,1}(\Omega)$, since $$\int_\Omega\abs{\nabla W}\le\DN_s(w)^{1/2}\left(\int_\Omega\sigma^{-a}\right)^{1/2}<\infty.$$ Therefore, when $\eps\to0$ the integrals over $S_\eps$ tend to zero and the integral over the level set tends to $\int_\Gamma w\,ds$. This proves \eqref{L1}.
\end{proof}

\subsection{The energy of the test function}
Let $w\in H^s(\Gamma)$ and
\begin{equation}\label{us}
u=\frac{\sigma^{1+a}}{1+a}\,W .
\end{equation}

\begin{proposition}\label{p:upperS}
We have
\[
\Bigl|\int_\Omega\sigma^a\bigl(\dv(\sigma^{-a}\nabla u)\bigr)^2-\frac1{1-s}\,\DN_s(w)\Bigr|\le C\norm w\bigl(\DN_s(w)^{1/2}+\norm w\bigr).
\]
\end{proposition}
\begin{proof}
From \eqref{sigmaLap},
\begin{equation}\label{divu}
\dv(\sigma^{-a}\nabla u)=\dv\Bigl(W\nabla\sigma+\frac\sigma{1+a}\nabla W\Bigr)=\frac2{1+a}\,\partial W+W\Delta\sigma .
\end{equation}
Now, for a smooth vector field $Y$ we have, as in \eqref{poho},
\[
\dv\bigl(\sigma^a\abs{\nabla W}^2Y-2\sigma^a(Y\cdot\nabla W)\nabla W\bigr)=\abs{\nabla W}^2\dv(\sigma^aY)-2\sigma^a\,\nabla_{\nabla W}Y\cdot\nabla W .
\]
We take $Y=\sigma\nabla\sigma$ and we integrate. There are no boundary terms. In fact, if we multiply the field by $\theta(\sigma/\eps)$ as in Section~\ref{sec:poli}, the terms with $\theta'$ are bounded by $C\int_{\{\sigma\le\eps\}}\sigma^a\abs{\nabla W}^2$, that tends to zero. So we obtain
\begin{equation}\label{idS}
\int_\Omega\sigma^a\Bigl((1+a)\abs{\nabla\sigma}^2\abs{\nabla W}^2-2(\partial W)^2\Bigr)=-\int_\Omega\sigma^{1+a}E(\nabla W,\nabla W).
\end{equation}
On the other hand, with $\eta=\sigma W$ in \eqref{weakW} and by Lemma~\ref{l:Wa},
\begin{equation}\label{sigma1}
\int_\Omega\sigma^{1+a}\abs{\nabla W}^2=-\int_\Omega\sigma^aW\,\partial W\le C\norm w\,\DN_s(w)^{1/2}.
\end{equation}
Therefore, by \eqref{grad} and \eqref{idS},
\[
\int_\Omega\sigma^a(\partial W)^2=\frac{1+a}2\,\DN_s(w)+O\bigl(\norm w\,\DN_s(w)^{1/2}\bigr).
\]
Now we expand the square of \eqref{divu}. Since $\frac4{(1+a)^2}\cdot\frac{1+a}2=\frac1{1-s}$, the result follows from Lemma~\ref{l:Wa}.
\end{proof}

\subsection{A weighted Hardy inequality}
The following result is the main technical point of this section. For $a=0$ it is a consequence of the classical Hardy inequality and $H^2$ regularity.

\begin{lemma}\label{l:hardy}
There is a constant $C>0$ such that, for every $\varphi\in C^\infty_c(\Omega)$,
\begin{equation}\label{hardy}
\int_\Omega\sigma^{-a-2}\abs{\nabla\varphi}^2+\int_\Omega\sigma^{-a}\abs{D^2\varphi}^2\le C\int_\Omega\sigma^a\bigl(\dv(\sigma^{-a}\nabla\varphi)\bigr)^2 .
\end{equation}
\end{lemma}
\begin{proof}
We denote
\begin{gather*}
\cN=\int_\Omega\sigma^a\bigl(\dv(\sigma^{-a}\nabla\varphi)\bigr)^2,\qquad\cK=\int_\Omega\sigma^{-a-2}\abs{\nabla\varphi}^2,\\
\cM=\int_\Omega\sigma^{-a}\abs{D^2\varphi}^2,\qquad\cR=\int_\Omega\sigma^{-a-1}\abs{\nabla\varphi}^2 .
\end{gather*}
Notice that $\cR$ has one power of $\sigma$ more than $\cK$. The proof has three steps.

\emph{Step 1: we have}
\begin{equation}\label{h1}
\cN=\cM-a\int_\Omega\sigma^{-a-2}(\partial\varphi)^2+O(\cR).
\end{equation}
Since $\dv(\sigma^{-a}\nabla\varphi)=\sigma^{-a}(\Delta\varphi-a\sigma^{-1}\partial\varphi)$,
\begin{equation}\label{h2}
\cN=\int_\Omega\sigma^{-a}(\Delta\varphi)^2-2a\int_\Omega\sigma^{-a-1}\partial\varphi\,\Delta\varphi+a^2\int_\Omega\sigma^{-a-2}(\partial\varphi)^2 .
\end{equation}
By Bochner's formula,
\[
(\Delta\varphi)^2-\abs{D^2\varphi}^2=\dv\Bigl(\Delta\varphi\,\nabla\varphi-\frac12\nabla\abs{\nabla\varphi}^2\Bigr)+\Ric(\nabla\varphi,\nabla\varphi).
\]
We multiply by $\sigma^{-a}$ and integrate by parts to obtain
\begin{equation}\label{h3}
\int_\Omega\sigma^{-a}(\Delta\varphi)^2=\cM+a\int_\Omega\sigma^{-a-1}\partial\varphi\,\Delta\varphi-\frac a2\int_\Omega\sigma^{-a-1}\partial(\abs{\nabla\varphi}^2)+O(\cR).
\end{equation}
Now, using \eqref{grad},
\begin{equation}\label{h4}
\int_\Omega\sigma^{-a-1}\partial(\abs{\nabla\varphi}^2)=-\int_\Omega\abs{\nabla\varphi}^2\dv(\sigma^{-a-1}\nabla\sigma)=(1+a)\,\cK+O(\cR),
\end{equation}
and, integrating by parts and using \eqref{h4},
\begin{equation}\label{h5}
\begin{aligned}
\int_\Omega\sigma^{-a-1}\partial\varphi\,\Delta\varphi&=(1+a)\int_\Omega\sigma^{-a-2}(\partial\varphi)^2-\int_\Omega\sigma^{-a-1}\Bigl(\frac12\partial(\abs{\nabla\varphi}^2)+D^2\sigma(\nabla\varphi,\nabla\varphi)\Bigr)\\
&=(1+a)\int_\Omega\sigma^{-a-2}(\partial\varphi)^2-\frac{1+a}2\,\cK+O(\cR).
\end{aligned}
\end{equation}
If we replace \eqref{h3}, \eqref{h4} and \eqref{h5} in \eqref{h2}, the terms with $\cK$ cancel and we get \eqref{h1}.

\emph{Step 2: we have}
\begin{equation}\label{h6}
\cK+\cM\le C(\cN+\cR).
\end{equation}
Let $f=\abs{\nabla\varphi}$, that is a Lipschitz function with compact support and satisfies $\abs{\nabla f}\le\abs{D^2\varphi}$. Integrating the divergence of $\sigma^{-a-1}f^2\nabla\sigma$, and using \eqref{grad},
\[
(1+a)\,\cK\le2\int_\Omega\sigma^{-a-1}f\,\abs{\nabla f}+C\int_\Omega\sigma^{-a}f\,\abs{\nabla f}+C\cR .
\]
Hence, by Young's inequality, for every $\delta>0$ there is $C_\delta$ such that
\begin{equation}\label{h7}
\Bigl(\frac{1+a}2\Bigr)^2\cK\le(1+\delta)\,\cM+C_\delta\cR .
\end{equation}
If $a\le0$, then \eqref{h6} follows from \eqref{h1} and \eqref{h7}, because the second term on the right-hand side of \eqref{h1} is nonnegative. If $0<a<1$, since $(\partial\varphi)^2\le(1+C\sigma)\abs{\nabla\varphi}^2$, from \eqref{h1} and \eqref{h7} we get
\[
\cN\ge\cM-a\,\cK-C\cR\ge\Bigl(1-\frac{4a(1+\delta)}{(1+a)^2}\Bigr)\cM-C_\delta\cR .
\]
Observe that $4a<(1+a)^2$, because $a\ne1$. So we can choose $\delta$ such that the coefficient of $\cM$ is positive, and \eqref{h6} follows using \eqref{h7} once more.

\emph{Step 3: conclusion.} For every $\eps>0$,
\[
\cR\le\eps\,\cK+\eps^{-1}\int_\Omega\sigma^{-a}\abs{\nabla\varphi}^2,
\]
as one sees by considering separately the sets $\{\sigma\le\eps\}$ and $\{\sigma>\eps\}$. Then, choosing $\eps$ small, from \eqref{h6} we obtain
\[
\cK+\cM\le C\,\cN+C\int_\Omega\sigma^{-a}\abs{\nabla\varphi}^2 .
\]
Finally, integrating by parts and using Lemma~\ref{l:poinc},
\[
\int_\Omega\sigma^{-a}\abs{\nabla\varphi}^2=-\int_\Omega\varphi\,\dv(\sigma^{-a}\nabla\varphi)\le\cN^{1/2}\Bigl(\int_\Omega\sigma^{-a}\varphi^2\Bigr)^{1/2}\le C\,\cN^{1/2}\Bigl(\int_\Omega\sigma^{-a}\abs{\nabla\varphi}^2\Bigr)^{1/2},
\]
and so the last integral is bounded by $C\,\cN$. This finishes the proof.
\end{proof}

\subsection{The variational problem}
Let us now give the precise definition of \eqref{qs}. Let $\cX_0$ be the completion of $C^\infty_c(\Omega)$ with respect to the norm
\[
\norm\varphi_{\cX}:=\Bigl(\int_\Omega\sigma^a\bigl(\dv(\sigma^{-a}\nabla\varphi)\bigr)^2\Bigr)^{1/2}.
\]
By Lemmas~\ref{l:poinc} and~\ref{l:hardy}, $\cX_0$ is a space of functions contained in $H^1_0(\Omega,\sigma^{-a})$, and \eqref{hardy} holds for every $\varphi\in\cX_0$. We say that $v$ is admissible for $w\in H^s(\Gamma)$ if $v-u\in\cX_0$, where $u$ is given by \eqref{us}, and $q_s(w)$ is the minimum of $\int_\Omega\sigma^a(\dv(\sigma^{-a}\nabla v))^2$ among the admissible functions. For these functions, $v=0$ and $\sigma^{-a}\dn v=w$ on $\Gamma$, in the sense that
\begin{equation}\label{sense}
\int_\Omega\sigma^{-a}\nabla v\cdot\nabla\eta+\int_\Omega\eta\,\dv(\sigma^{-a}\nabla v)=-\int_\Gamma w\,\eta\,ds\qquad\text{for every }\eta\in C^1(\overline\Omega).
\end{equation}
In fact, this is clear for the functions of $C^\infty_c(\Omega)$ with $w=0$, and for $u$ it follows from $\sigma^{-a}\nabla u=W\nabla\sigma+\frac\sigma{1+a}\nabla W$. In particular, $v$ determines $w$. For $s=\frac12$ we have $\cX_0=H^2_0(\Omega)$, and we recover the definition of $q$.

\begin{proposition}\label{p:nearS}
For every $w\in H^s(\Gamma)$ and $u$ as in \eqref{us},
\[
0\le\int_\Omega\sigma^a\bigl(\dv(\sigma^{-a}\nabla u)\bigr)^2-q_s(w)\le C\norm w^2 .
\]
\end{proposition}
\begin{proof}
As in the proof of Proposition~\ref{p:near2}, it is enough to show that
\begin{equation}\label{almostS}
\Bigl|\int_\Omega\sigma^a\dv(\sigma^{-a}\nabla u)\,\dv(\sigma^{-a}\nabla\varphi)\Bigr|\le C\norm w\,\norm\varphi_{\cX}\qquad\text{for every }\varphi\in C^\infty_c(\Omega).
\end{equation}
By \eqref{divu}, the integral on the left-hand side is equal to
\[
\frac2{1+a}\int_\Omega\sigma^a\,\partial W\,\dv(\sigma^{-a}\nabla\varphi)+\int_\Omega\sigma^aW\Delta\sigma\,\dv(\sigma^{-a}\nabla\varphi),
\]
and the second term is bounded by $C\norm w\norm\varphi_{\cX}$ by Lemma~\ref{l:Wa}. For the first one, observe that \eqref{sigmaLap} gives
\[
\sigma^{-a}\nabla(\sigma^a\partial W)=\nabla(\partial W)+a\sigma^{-1}\partial W\,\nabla\sigma=\nabla(\partial W)-\Delta W\,\nabla\sigma .
\]
Integrating the same pointwise identity that we used to prove \eqref{claim}, but now without assuming that $W$ is harmonic, we obtain
\[
\int_\Omega\bigl(\nabla(\partial W)-\Delta W\,\nabla\sigma\bigr)\cdot\nabla\varphi=-\int_\Omega E(\nabla W,\nabla\varphi).
\]
Therefore, by Lemmas~\ref{l:Wa} and~\ref{l:hardy},
\begin{align*}
\Bigl|\int_\Omega\sigma^a\,\partial W\,\dv(\sigma^{-a}\nabla\varphi)\Bigr|=\Bigl|\int_\Omega E(\nabla W,\nabla\varphi)\Bigr|&\le C\Bigl(\int_\Omega\sigma^{2+a}\abs{\nabla W}^2\Bigr)^{1/2}\Bigl(\int_\Omega\sigma^{-a-2}\abs{\nabla\varphi}^2\Bigr)^{1/2}\\
&\le C\norm w\,\norm\varphi_{\cX},
\end{align*}
and the proof is complete.
\end{proof}

\subsection{Proof of Theorem \ref{t:cs}}
Estimate \eqref{csq} follows from Propositions~\ref{p:upperS} and~\ref{p:nearS}. In particular, $q_s$ is a continuous quadratic form in $H^s(\Gamma)$. Moreover, if $q_s(w)=0$ and $v$ is the minimizer, then $\dv(\sigma^{-a}\nabla v)=0$. Since $v\in H^1_0(\Omega,\sigma^{-a})$, we get $v=0$, and then $w=0$ by \eqref{sense}. As the embedding of $H^s(\Gamma)$ in $L^2(\Gamma)$ is compact, from \eqref{csq} we deduce that $q_s(w)\ge c(\DN_s(w)+\norm w^2)$. By H\"older's inequality and the compactness of the Sobolev embeddings, the form $\int_\Gamma\vr w^2$ is compact in $H^s(\Gamma)$ if $\vr\in L^p(\Gamma)$, $p\ge1$ and $p>\frac{n-1}{2s}$. So the eigenvalues $\lambda_{s,k}$ are well defined and they tend to infinity. The comparison with $\eta_{s,k}$ follows from \eqref{csq} as in the proof of Theorem~\ref{t:main}. In fact, if $t(w)=\DN_s(w)/\int_\Gamma\vr w^2$, the quotients $q_s(w)/\int_\Gamma\vr w^2$ and $t(w)/(1-s)$ differ at most by $C(1+\sqrt{t(w)})$, and the rest of the argument is the same.\qed

\subsection{Comparison with the Laplacian of the boundary}
We write $d=n-1$ and $\Lambda=(-\Delta_\Gamma)^{1/2}$, as in Section~\ref{sec:weyl}. Let $\{e_j\}$ be an orthonormal basis of $L^2(\Gamma)$ with $-\Delta_\Gamma e_j=\mu_je_j$. We consider the cylinder $Z=\Gamma\times(0,\infty)$ with the product metric $dt^2+g_\Gamma$. We denote by $\nabla_0$ its gradient, and all the integrals over $Z$ are with respect to $ds\,dt$.

Let $\phi$ be the solution of $(t^a\phi')'=t^a\phi$ in $(0,\infty)$ with $\phi(0)=1$ that tends to zero at infinity. It is decreasing, and so $0<\phi\le1$. By \eqref{ds} at the frequency $\abs\xi=1$, $-\lim_{t\to0}t^a\phi'(t)=d_s$. After a dilation we get that, for every $\mu\ge0$,
\begin{equation}\label{oned}
\int_0^\infty t^a\bigl((f')^2+\mu f^2\bigr)\,dt\ge d_s\,\mu^s f(0)^2
\end{equation}
for every $f$ such that the left-hand side is finite.

For $w=\sum c_je_j$, a finite sum, we define $V(\cdot,t)=\sum c_j\,\phi(\sqrt{\mu_j}\,t)\,e_j$. Then $V(\cdot,0)=w$, $\norm{V(\cdot,t)}\le\norm w$ for every $t$, and
\begin{equation}\label{cyl}
\int_Zt^a\,\nabla_0V\cdot\nabla_0\eta=d_s\,\ip{\Lambda^{2s}w}{\eta(\cdot,0)}
\end{equation}
for every $\eta$ with bounded support and $\int_Zt^a(\eta^2+\abs{\nabla_0\eta}^2)<\infty$.

\begin{proposition}\label{p:cyl}
For every $w\in H^s(\Gamma)$,
\begin{align}
d_s\ip{\Lambda^{2s}w}w&\le\DN_s(w)+C\norm w\bigl(\DN_s(w)^{1/2}+\norm w\bigr),\label{cyl1}\\
\DN_s(w)&\le d_s\ip{\Lambda^{2s}w}w+C\norm w\bigl(\ip{\Lambda^{2s}w}w^{1/2}+\norm w\bigr).\label{cyl2}
\end{align}
\end{proposition}
\begin{proof}
Let $t$ be the distance to $\Gamma$. For $\delta$ small, the normal coordinates identify $\{t<\delta\}\subset\Omega$ with $\Gamma\times(0,\delta)$, and the metric is $dt^2+h_t$ with $h_0=g_\Gamma$. Since $\sigma=t(1+O(t))$, for every $v$ we have in this set
\begin{equation}\label{metric}
\sigma^a\abs{\nabla v}^2dx=(1+O(t))\,t^a\abs{\nabla_0v}^2\,ds\,dt .
\end{equation}
We fix $\delta$ and a smooth function $\chi=\chi(t)$ with $\chi=1$ for $t<\delta/3$ and $\chi=0$ for $t>2\delta/3$.

Let us prove \eqref{cyl1}. Let $W$ be the solution of \eqref{weakW}. We have $\chi^2W-W\in H^1_0(\Omega,\sigma^a)$. So, using $\chi^2W-W$ as a test function in \eqref{weakW}, and by Lemma~\ref{l:Wa},
\[
\int_\Omega\sigma^a\abs{\nabla(\chi W)}^2=\int_\Omega\sigma^a\nabla W\cdot\nabla(\chi^2W)+\int_\Omega\sigma^aW^2\abs{\nabla\chi}^2=\DN_s(w)+O(\norm w^2).
\]
Moreover, by \eqref{sigma1}, $\int_\Omega\sigma^{1+a}\abs{\nabla W}^2\le C\norm w\,\DN_s(w)^{1/2}$, and hence
\[
\int_\Omega\sigma^{1+a}\abs{\nabla(\chi W)}^2\le C\norm w\bigl(\DN_s(w)^{1/2}+\norm w\bigr).
\]
Now we consider $\chi W$ as a function in $Z$, extended by zero for $t\ge\delta$. We apply \eqref{oned} to each one of its coefficients in the basis $\{e_j\}$, and we add. From \eqref{metric} it follows that
\[
d_s\ip{\Lambda^{2s}w}w\le\int_Zt^a\abs{\nabla_0(\chi W)}^2\le\int_\Omega\sigma^a\abs{\nabla(\chi W)}^2+C\int_\Omega\sigma^{1+a}\abs{\nabla(\chi W)}^2,
\]
and \eqref{cyl1} is proved.

For \eqref{cyl2} we can assume, by density, that $w$ is a finite sum of eigenfunctions. We consider $\chi V$ as a function in $\Omega$, extended by zero. Its trace is $w$, and so $\DN_s(w)\le\int_\Omega\sigma^a\abs{\nabla(\chi V)}^2$. Let $\mathcal I=d_s\ip{\Lambda^{2s}w}w$. By \eqref{cyl} with $\eta=\chi^2V$, and since $\norm{V(\cdot,t)}\le\norm w$,
\[
\int_Zt^a\abs{\nabla_0(\chi V)}^2=\mathcal I+\int_Zt^a(\chi')^2V^2=\mathcal I+O(\norm w^2).
\]
In the same way, \eqref{cyl} with $\eta=t\chi^2V$, that vanishes for $t=0$, gives
\[
\int_Zt^{1+a}\chi^2\abs{\nabla_0V}^2=-\int_Zt^a(\chi^2+2t\chi\chi')\,V\,\partial_tV\le C\norm w\Bigl(\int_Zt^a\abs{\nabla_0V}^2\Bigr)^{1/2}=C\norm w\,\mathcal I^{1/2}.
\]
By \eqref{metric}, these two estimates imply \eqref{cyl2}.
\end{proof}

Observe that here the lateral walls and the lack of coercivity that complicate the bracketing method for the bilaplacian do not appear. In fact, a function of the energy space multiplied by $\chi$ is still in the energy space, and the error is controlled by $\norm w$.

\subsection{Proof of Theorem \ref{t:csw}}
By \eqref{cyl1} and \eqref{cyl2}, $\ip{\Lambda^{2s}w}w+\norm w^2$ and $\DN_s(w)+\norm w^2$ are equivalent, and \eqref{csL} follows. In order to prove \eqref{csweyl} we follow Section~\ref{sec:weyl}. For a continuous quadratic form $b$ in $H^s(\Gamma)$, we denote by $N(\tau;b,\vr)$ the largest dimension of a subspace of $H^s(\Gamma)$ where $b(w)\le\tau\int_\Gamma\vr w^2$. If $b=\DN_s$, that vanishes on the constants, we have $N(\tau;\DN_s,\vr)=N(\tau+1;\DN_s+\int_\Gamma\vr w^2,\vr)$, and the form $\DN_s(w)+\int_\Gamma\vr w^2$ is coercive in $H^s(\Gamma)$, since $\Omega$ is connected and $\vr\not\equiv0$. So this number is finite, and it is the number of eigenvalues $\eta_{s,k}\le\tau$ also when $\vr$ vanishes on a part of $\Gamma$. Let
\[
\beta=\frac d{2s},\qquad p\ge1,\qquad p>\beta .
\]

\begin{lemma}\label{l:weylS}
Let $\kappa>0$ and $0\le\vr\in L^p(\Gamma)$. Then $N(\tau;\Lambda^{2s}+\kappa,\vr)\le C\norm\vr_{L^p(\Gamma)}^\beta\tau^\beta$ for every $\tau>0$, with $C$ independent of $\vr$, and
\[
\lim_{\tau\to\infty}\tau^{-\beta}N(\tau;\Lambda^{2s}+\kappa,\vr)=\frac{\omega_d}{(2\pi)^d}\int_\Gamma\vr^\beta\,ds .
\]
\end{lemma}
\begin{proof}
For the first statement we argue as in Lemma~\ref{l:cwikel}. With $B=\Lambda+1$, $b=\vr^{1/2}$ and $r=2p$, it is enough to show that
\[
s_m(bB^{-s})\le C\norm b_{L^r(\Gamma)}\,m^{-s/d},\qquad m\ge1 .
\]
Let $E_j$ be the spectral projections of that proof. Since $r\ge2$, we have $\norm{bE_j}_{\Sch_r}\le C2^{jd/r}\norm b_{L^r}$. As $r>d/s$, the $\Sch_r$ norm of $\sum_{j\ge J}bE_jB^{-s}$ is bounded by $C\norm b_{L^r}2^{-J(s-d/r)}$, and $\sum_{j<J}E_j$ has rank at most $C2^{Jd}$. Taking $m\approx2^{Jd}$ we obtain the estimate.

If $\vr$ is smooth and positive, $N(\tau;\Lambda^{2s}+\kappa,\vr)$ is the counting function of $\vr^{-1/2}(\Lambda^{2s}+\kappa)\vr^{-1/2}$. This is a positive elliptic pseudodifferential operator of order $2s$ with principal symbol $\abs\xi^{2s}/\vr$, and the limit is the classical Weyl law, that follows from the case of order one \cite{Ho} applied to its power $\frac1{2s}$. In the general case we approximate $\vr$ in $L^p(\Gamma)$ by smooth positive functions, using \eqref{sub} and the first statement, as in Step~2 of the proof of Proposition~\ref{p:weylL}. Notice that $\vr\mapsto\int_\Gamma\vr^\beta\,ds$ is continuous in $L^p(\Gamma)$, since $p>\beta$.
\end{proof}

Now let $b$ be one of the forms $q_s$ or $\DN_s$, and let $c_0=\frac{d_s}{1-s}$ or $c_0=d_s$, respectively. By \eqref{csq} and \eqref{csL}, for every $0<\eps<c_0$ there is $C_\eps\ge1$ such that
\[
(c_0-\eps)\ip{\Lambda^{2s}w}w-C_\eps\norm w^2\le b(w)\le(c_0+\eps)\ip{\Lambda^{2s}w}w+C_\eps\norm w^2 .
\]
This is the analogue of \eqref{sandwich}. The rest of the proof of Proposition~\ref{p:weylq} is the same, with $\Lambda^{2s}$ in place of $\Lambda$, and it gives, for every $\theta>0$,
\begin{align*}
\limsup_{\tau\to\infty}\tau^{-\beta}N(\tau;b,\vr)&\le\frac{\omega_d}{(2\pi)^d(c_0-\eps)^\beta}\int_\Gamma(\vr+\theta)^\beta\,ds,\\
\liminf_{\tau\to\infty}\tau^{-\beta}N(\tau;b,\vr)&\ge\frac{\omega_d}{(2\pi)^d(c_0+\eps)^\beta}\int_\Gamma\vr^\beta\,ds .
\end{align*}
We let $\theta\to0$ and $\eps\to0$. Since $N(\tau;q_s,\vr)=\#\{k:\lambda_{s,k}\le\tau\}$ and $N(\tau;\DN_s,\vr)=\#\{k:\eta_{s,k}\le\tau\}$, this proves \eqref{csweyl}.\qed

\begin{remark}
If $\vr=1$, by \eqref{csL} and Theorem~\ref{t:cs} we also have
\[
\eta_{s,k}=d_s\,\mu_k^s+O\bigl(1+\mu_k^{s/2}\bigr)\qquad\text{and}\qquad\lambda_{s,k}=\frac{d_s}{1-s}\,\mu_k^s+O\bigl(1+\mu_k^{s/2}\bigr),
\]
where $0=\mu_1\le\mu_2\le\cdots$ are the eigenvalues of $-\Delta_\Gamma$.
\end{remark}

\begin{remark}\label{r:sharp}
We do not know if the error in Theorem~\ref{t:cs} is optimal. In the unit disc with $\vr=1$ and $\sigma=(1-r^2)/2$, the forms $q_s$ and $\DN_s$ can be computed on each Fourier mode in terms of hypergeometric functions. The numerical values suggest that in this case $q_s-\frac1{1-s}\DN_s$ is of order $2s-1$, while \eqref{csq} only says that it is of order $s$. For instance, for $s=\frac14,\frac25,\frac35,\frac7{10},\frac{17}{20}$, when the frequency goes from $32$ to $64$ this difference is multiplied by $2^\theta$ with $\abs{\theta-(2s-1)}<0.01$. If this were true in general, for $s<\frac12$ the differences $\lambda_{s,k}-\frac1{1-s}\eta_{s,k}$ would tend to zero.
\end{remark}

\section{The second term}\label{sec:second}

In this section we prove Theorem~\ref{t:second}. We assume that all the data are smooth.

\subsection{Proof of Theorem \ref{t:second}(i)}
Since $\Delta^m$ with Dirichlet conditions is an elliptic boundary value problem, the operator associated to $q_m$ is obtained by composing the corresponding Poisson operator with a differential boundary operator. So it is a classical pseudodifferential operator of order one on $\Gamma$, and its symbol at a point is determined by the derivatives of the metric at that point. By Theorem~\ref{t:poli}, $q_m-m\DN$ is of order zero.

We fix a point of $\Gamma$ and we take boundary normal coordinates $(x,t)$ centered at that point, so that $g=dt^2+h_t$ and $x$ are normal coordinates for $h_0$. By homogeneity with respect to dilations, the principal symbol of $q_m-m\DN$ at this point is linear in the first derivatives of the metric. The tangential ones vanish, and the normal ones are given by $\II$. Therefore the symbol is a linear function of $\II$ that is homogeneous of degree zero in $\xi$ and invariant under the orthogonal transformations that fix $\xi$ (for $n=3$ the only rotation that fixes $\xi$ is the identity, and one has to use the reflection), that is
\[
c_1H+c_2\,\II(\hat\xi,\hat\xi).
\]
If $n\ge3$ the constants are unique. If $n=2$ then $H=\II(\hat\xi,\hat\xi)$, and only the sum $c_1+c_2$ is determined.

Let us see that $c_1$ and $c_2$ do not depend on the dimension. If we replace $\Omega$ by $\Omega\times\Sp^1$ with the product metric, and we consider functions that do not depend on the new variable, then $q_m$ and $\DN$ do not change, and neither do $H$ and $\II(\hat\xi,\hat\xi)$. So the constants for $n+1$ are also valid for $n$.

It remains to compute them. In the unit ball $\II$ is the identity and $H=n-1$. With $\vr=1$, the spherical harmonics of degree $k$ satisfy $\DN=k$ and, by Proposition~\ref{p:ball}, $q_m-m\DN$ is equal to $\frac{m(m+n-2)}2$ if $m$ is even and to $\frac{(m-1)(m+n-1)}2$ if $m$ is odd. Hence
\[
c_1(n-1)+c_2=\begin{cases}\frac m2(n-1)+\frac{m(m-1)}2&\text{if $m$ is even,}\\[2pt] \frac{m-1}2(n-1)+\frac{m(m-1)}2&\text{if $m$ is odd,}\end{cases}
\]
for every $n$, and so $c_1=\lfloor m/2\rfloor$ and $c_2=\frac{m(m-1)}2$.\qed

\medskip
The same argument gives $\DN=\Lambda+\frac12\bigl(\II(\hat\xi,\hat\xi)-H\bigr)$ modulo operators of order $-1$. In fact, in the unit ball, on the spherical harmonics of degree $k$,
\[
\DN-\Lambda=k-\sqrt{k(k+n-2)}\to-\frac{n-2}2=\frac12\bigl(1-(n-1)\bigr)\qquad\text{as }k\to\infty,
\]
and since this holds for every $n$, the constants are $\frac12$ for $\II(\hat\xi,\hat\xi)$ and $-\frac12$ for $H$. So formula \eqref{symbol} can also be written as
\begin{equation}\label{symbolL}
q_m=m\Lambda+\frac{m^2}2\,\II(\hat\xi,\hat\xi)-\frac{\epsilon_m}2\,H,\qquad\epsilon_m=\begin{cases}0&\text{if $m$ is even,}\\1&\text{if $m$ is odd.}\end{cases}
\end{equation}

\begin{remark}\label{r:direct}
For $m=2$ the second term can be read directly from the test function, by \eqref{explicit}. Let $\sigma$ be the distance to $\Gamma$ near $\Gamma$. Then the first integral in \eqref{explicit} vanishes near $\Gamma$. On $\Gamma$ we have $D^2\sigma=-\II$ and $\Delta\sigma=-H$, so the last integral contributes $-2\int_\Gamma\Delta\sigma\,w^2=2\int_\Gamma Hw^2$. In the second one, $E(\zeta,\zeta)=-H\abs\zeta^2+2\,\II(\zeta,\zeta)$. At high frequency $\int\sigma\abs{\nabla W}^2$ and $\int\sigma\abs{\nabla_\Gamma W}^2$ are $\frac12\norm w^2$ and $\frac14\norm w^2$, so this integral contributes the symbol $-H+\II(\hat\xi,\hat\xi)$. The sum is $H+\II(\hat\xi,\hat\xi)$, in agreement with \eqref{symbol}.
\end{remark}

\begin{remark}
Formula \eqref{symbol} has an interpretation in conformal geometry. Let $d=n-1$. The conformal Laplacian has the boundary operator $\mathcal P_1=\DN+\frac{d-1}{2d}H$, and for the bilaplacian in $\R^n$ the conformally covariant form with $u=0$ is $q-\frac2dH$, see \cite{Ca1}. By \eqref{symbol}, $q-\frac2dH-2\mathcal P_1$ has the symbol $\II(\hat\xi,\hat\xi)-\frac Hd$, the trace-free part of $\II$, that is a conformal invariant. In the ball it vanishes, and the equality $q-\frac2dH=2\mathcal P_1$ is exact: on the spherical harmonics of degree $k$ both sides are $2k+n-2$.
\end{remark}

\subsection{Proof of Theorem \ref{t:second}(ii) and (iii)}
Now $n=2$ and $H=\II(\hat\xi,\hat\xi)=\kappa$, the geodesic curvature of $\Gamma$. Let $\gamma_m=\lfloor\frac{m^2}2\rfloor$. Since $\lfloor\frac m2\rfloor+\frac{m(m-1)}2=\gamma_m$, \eqref{symbol} gives $q_m=m\DN+\gamma_m\kappa$ modulo operators of order $-1$.

Let $\Gamma_0,\dots,\Gamma_N$ be the connected components of $\Gamma$ and $L_i=\int_{\Gamma_i}\vr\,ds$. On each $\Gamma_i$ we use the variable $x=\int\vr\,ds$, so that $\Gamma_i$ is a circle of length $L_i$ and $\int_{\Gamma_i}\vr w^2\,ds=\int w^2\,dx$. In dimension two, $\DN$ is equal to the direct sum of the operators $\abs{D_x}$ on these circles modulo a smoothing operator, see \cite{GPPS}. Here we have used that, modulo smoothing operators, the form of $\abs{D_x}$ is invariant under changes of variables. Therefore, the numbers $\eta_k$ and $\lm k$ are, respectively, the eigenvalues of
\[
\bigoplus_i\abs{D_x}+R_1\qquad\text{and}\qquad\bigoplus_i\bigl(m\abs{D_x}+V\bigr)+R_2,\qquad V=\frac{\gamma_m\kappa}\vr,
\]
where $R_1$ and $R_2$ are self-adjoint operators of order $-1$.

The next step is to replace $V$ by its mean value in each component,
\[
\overline V_i=\frac1{L_i}\int_{\Gamma_i}V\,dx=\frac{\gamma_m}{L_i}\int_{\Gamma_i}\kappa\,ds .
\]
Let $\Phi$ be a periodic function with $m\Phi'=V-\overline V_i$, and let $U$ be a pseudodifferential operator of order zero with symbol $e^{-i\sgn(\xi)\Phi(x)}$ for $\abs\xi\ge1$. The principal symbol of $[m\abs{D_x},U]$ is $-m\Phi'$ times that of $U$, and so
\[
\bigl(m\abs{D_x}+V\bigr)U=U\bigl(m\abs{D_x}+\overline V_i\bigr)+\text{an operator of order }-1 .
\]
Moreover, $U^*U-1$ is of order $-1$, and $U$ is a Fredholm operator of index zero, since it can be deformed to the identity replacing $\Phi$ by $\theta\Phi$, $0\le\theta\le1$. So, modifying $U$ by an operator of order $-1$, we can assume that it is unitary. We conclude that the $\lm k$ are the eigenvalues of
\begin{equation}\label{diag}
\bigoplus_i\bigl(m\abs{D_x}+\overline V_i\bigr)+R_3,
\end{equation}
with $R_3$ self-adjoint and of order $-1$.

Let $\Lambda=\bigoplus_i\abs{D_x}$. Since $\pm R_3\le C(1+\Lambda)^{-1}$, by the min--max principle the $k$-th eigenvalue of \eqref{diag} is between those of $\bigoplus_i(m\abs{D_x}+\overline V_i)\pm C(1+\Lambda)^{-1}$. These operators are diagonal in the Fourier basis, and so the $k$-th eigenvalue of \eqref{diag} differs by $o(1)$ from the $k$-th element, in increasing order, of the list
\[
\overline V_i\quad\text{(once)},\qquad\frac{2\pi mj}{L_i}+\overline V_i\quad\text{(twice, for }j\ge1),\qquad0\le i\le N .
\]
In the same way, $\eta_k$ differs by $o(1)$ from the $k$-th element of the list
\begin{equation}\label{list}
0\quad\text{(once)},\qquad\frac{2\pi j}{L_i}\quad\text{(twice, for }j\ge1),\qquad0\le i\le N .
\end{equation}

If $\Gamma$ is connected, then $\lm k-m\eta_k\to\overline V_0=\frac{\gamma_m}{L_0}\int_\Gamma\kappa\,ds$, and (ii) follows from the Gauss--Bonnet theorem, $\int_\Gamma\kappa\,ds=2\pi\chi(\Omega)-\int_\Omega K$.

Assume now that $\Omega\subset\R^2$ and $m$ is even, so that $\gamma_m=\frac{m^2}2$, and let $\Gamma_0$ be the outer component. Then $\int_{\Gamma_0}\kappa\,ds=2\pi$ and $\int_{\Gamma_i}\kappa\,ds=-2\pi$ for $i\ge1$. So $\frac1m\overline V_i=\pm\frac m2\cdot\frac{2\pi}{L_i}$, that is, exactly $\frac m2$ steps of the list \eqref{list}. Dividing by $m$ the list of $\lm k$, we obtain the following. For the outer component the numbers are $\frac{2\pi j}{L_0}$, once for $j=\frac m2$ and twice for $j>\frac m2$. This is the part of \eqref{list} that corresponds to $\Gamma_0$, without $1+2(\frac m2-1)+1=m$ of its elements. For each hole the numbers are $\frac{2\pi j}{L_i}$, once for $j=-\frac m2$ and twice for $j>-\frac m2$. This is the part of \eqref{list} that corresponds to $\Gamma_i$, with $m$ more elements. Altogether, the list has $m(1-N)=m\chi(\Omega)$ fewer elements than \eqref{list} below any large number that does not belong to it. Hence, for large $k$, its $k$-th element is the element $k+m\chi(\Omega)$ of \eqref{list}, and \eqref{plane} follows.\qed

\begin{remark}
For $m$ odd, $m\ge3$, the zero order term is $\frac{m^2-1}2\kappa$, and the displacement is not an integer number of steps. If $\Omega$ has holes, $\lm k-m\eta_k$ does not converge in general.
\end{remark}

\begin{remark}\label{r:questions}
Let us finish with some questions that we have not been able to answer.
\begin{enumerate}
\item Is $\lambda_k-2\eta_k$ bounded for every Lipschitz metric? See Remark~\ref{r:metric}.
\item Does \eqref{simply} hold for $C^{1,1}$ boundaries? Formula \eqref{explicit} could be a starting point.
\item What happens for boundaries of class $C^{1,\alpha}$? A count of weights suggests that for $\alpha>\frac12$ one still has $q_m=m\DN+O(\norm w\hnorm w)$. For $\alpha\le\frac12$ the function $\sigma^{m-1}Pw$ may fail to be in $H^m(\Omega)$.
\item Is there an analogue of Theorem~\ref{t:cs} for the operators of order $2m$ with $m\ge3$? By Proposition~\ref{p:cms} one expects the factor $c_m(s)$.
\end{enumerate}
\end{remark}

\appendix

\section{On the bracketing method for the bilaplacian}\label{sec:liu}

In this appendix we explain why the proof of \eqref{weyl} given in \cite{Liu11} is not complete. We stress that the result stated there is true, by Corollary~\ref{c:weyl}. The page numbers are those of the published paper.

In \cite{Liu11} a neighborhood of $\Gamma$ is divided into cells $D_j$ that, after a change of variables, are cylinders with base on $\Gamma$. The goal is to prove that $A(\tau)=\#\{k:\lambda_k\le\tau\}$ satisfies
\begin{equation}\label{chain}
A^0(\tau)\le A(\tau)\le A^d(\tau)\le A^f(\tau),
\end{equation}
where $A^0$, $A^d$ and $A^f$ are sums over the cells of the counting functions of the quotient $\int\abs{\Delta u}^2/\int\vr(\dn u)^2$, with $u=0$ on the base and $u=\dn u=0$ on the top of the cell. On the lateral walls the condition is $u=0$ for $A^0$, there is no condition for $A^d$, and it is $\dn u=0$ for $A^f$. In boxes, $A^0$ and $A^f$ can be computed explicitly and both give the right constant. The difficulty is in the inequalities \eqref{chain}.

We begin with $A^d$. Let $\cK(D)$ be the space of functions $u\in H^2(D)$ with $u=0$ on the base and $u=\dn u=0$ on the top. Lemma~2.2 of \cite{Liu11} (p.~2170) states that the normal derivatives on the base of the functions of $\cK(D)$ with $\int_D\abs{\Delta u}^2\le1$ are precompact in $L^2$. The following result shows that this is not the case.

\begin{proposition}\label{p:counter}
Let $D=(0,b)\times(0,\ell)\subset\R^2$, with base $\{y=0\}$ and top $\{y=\ell\}$. For every $N\in\mathbb N$ and $\delta>0$ there is a subspace $V\subset\cK(D)$ of dimension $N$ such that
\[
\int_D\abs{\Delta u}^2\le\delta\int_0^b\abs{\partial_yu(x,0)}^2dx\qquad\text{for every }u\in V .
\]
In particular, for this cell and $\vr=1$ we have $A^d(\tau)=+\infty$ for every $\tau>0$.
\end{proposition}
\begin{proof}
Let $z=x+iy$ and $0<\eps<1$. Let $\chi=\chi(\abs z)$ be a smooth function with $\chi=1$ for $\abs z<r$ and $\chi=0$ for $\abs z>2r$, where $2r<\min\{b,\ell\}$. For $1\le j\le N$ we define
\[
u_j=\eps^{j+1/2}\,\chi\,h_j,\qquad h_j=\Imag\,(z+\eps)^{-j}.
\]
The pole $-\eps$ does not belong to $\overline D$, $h_j=0$ for $y=0$, and $u_j=0$ near the top. So $u_j\in\cK(D)$. Since $h_j$ is harmonic, $\Delta u_j$ is supported in $\{r\le\abs z\le2r\}$, where $h_j$ and its derivatives are bounded uniformly in $\eps$. Hence, for $u=\sum c_ju_j$ we have $\int_D\abs{\Delta u}^2\le C_N\eps^3\abs c^2$. On the other hand, on the base $\partial_yh_j=-j(x+\eps)^{-j-1}$, and with $x=\eps s$ we get
\[
\int_0^b\abs{\partial_yu(x,0)}^2dx\ge\int_0^{r/\eps}\Bigl|\sum_{j=1}^Nc_j\,j(1+s)^{-j-1}\Bigr|^2ds\ge c_N\abs c^2
\]
for $\eps$ small, with $c_N>0$, because the functions $(1+s)^{-j-1}$ are linearly independent. So it is enough to take $\eps$ small.
\end{proof}

In higher dimensions we can use the same functions of two of the variables. The reason behind this example is that the natural conditions on the free walls, $\Delta u=\dn\Delta u=0$, are satisfied by \emph{every} harmonic function, and so they do not define an elliptic boundary value problem for $\Delta^2$. The step that fails in the proof of the lemma is the claim that the limit of a normalized minimizing sequence has norm one (p.~2171). In fact, the sequence converges only away from the free walls, and it can concentrate there.

Next, the inequality $A^d\le A^f$ is Theorem~3.8 of \cite{Liu11} (p.~2180). By Proposition~\ref{p:counter}, it is false for a flat box with constant weight, where $A^d=\infty$ and $A^f<\infty$. Notice also that the space that corresponds to $A^f$ is a subspace of the one that corresponds to $A^d$. So, by the min--max principle, its eigenvalues are larger and the natural inequality is the opposite one.

Finally, for $A^0\le A$ the functions of the different cells are extended by zero and added (p.~2197 and p.~2209). These functions vanish on the lateral walls, but their normal derivatives do not, and so the extension does not belong to $H^2$. For a fourth order problem both traces should vanish. We do not claim that the inequality $A^0\le A$ is false, but it needs a different proof.

\section{Metrics of finite smoothness}\label{sec:finite}

In this appendix we prove the statements of Remark~\ref{r:metric}. We assume that $\Gamma$ is of class $C^{1,1}$.

\subsection{Theorem \ref{t:poli} for metrics of class \texorpdfstring{$C^{m-2,1}$}{C(m-2,1)}}
Let $g$ be of class $C^{m-2,1}$ and, if $m=2$, of class $C^{1,\alpha}$ for some $0<\alpha<1$. The difficulty is that $2m$ derivatives appear in the proof of Proposition~\ref{p:near}. To avoid this, we replace $g$ by a metric that is smooth in $\Omega$ and coincides with $g$ on $\Gamma$.

Let $\tilde g$ be the regularization of $g$ at scale $c\,\tau(x)$, where $\tau$ is the function in the proof of Lemma~\ref{l:sigma}, with a kernel whose moments of order $1$ to $m-1$ vanish. As usual, we work in charts and we use a partition of unity. If $m\ge3$, subtracting the Taylor polynomial of $g$ at each point we obtain
\begin{equation}\label{reg}
\abs{\partial^k(g-\tilde g)}\le C\sigma^{m-1-k}\ \ (k\le m-1),\qquad\abs{\partial^k\tilde g}\le C_k\max\{1,\sigma^{m-1-k}\}\ \ (k\ge0).
\end{equation}
If $m=2$, we have $\abs{\partial^k(g-\tilde g)}\le C\sigma^{1+\alpha-k}$ for $k\le1$ and $\abs{\partial^k\tilde g}\le C_k\sigma^{1+\alpha-k}$ for $k\ge2$. In both cases $\partial\tilde g\in\cA_0$. In fact, if $m\ge3$ then $\sigma\partial^2\tilde g\in\sigma\cA\subset\cB$. If $m=2$ then $\sigma\partial^2\tilde g=O(\sigma^\alpha)$, with the corresponding bounds for its derivatives, and $\sigma^{2\alpha-1}dx$ is a Carleson measure.

\emph{Step 1: the theorem holds for $\tilde g$.} We follow the proof in Section~\ref{sec:poli}. In the algebra $\cP$ we include $\tilde g$ and $\sigma^{k-1}\partial^k\tilde g$ for $k\ge1$. The curvature is no longer bounded, but $\Ric_{\tilde g}\in\sigma^{-1}\cA$, since it contains two derivatives of $\tilde g$. So the last term in \eqref{comm} maps $\cE_k^+$ into $\cE_{k+2}^+$, and this is exactly what we need for \eqref{lapX}. The interior estimates at scale $\sigma$ and \eqref{poisson} also hold. Therefore, if we denote with a tilde the objects that correspond to $\tilde g$, we have $\tilde q_m(w)=m\widetilde\DN(w)+O(\norm w^2)$, with the test function $u=\sigma^{m-1}\widetilde W/(m-1)!$.

\emph{Step 2: comparison of $\DN$ and $\widetilde\DN$.} Since $g-\tilde g=O(\sigma)$, by Dirichlet's principle and \eqref{w1} for both metrics, $\abs{\DN(w)-\widetilde\DN(w)}\le C\norm w^2$.

\emph{Step 3: comparison of the energies of $u$.} Both metrics coincide on $\Gamma$, so $u$ is also admissible for $q_m$. Let $e=D^m_gu-D^m_{\tilde g}u$. By \eqref{reg}, $e$ is a sum of terms bounded by $\sigma^{m-1-k}\abs{\partial^{m-k}u}$ with $0\le k\le m-1$, or by $\sigma^{1+\alpha-k}\abs{\partial^{2-k}u}$ with $k\le1$ if $m=2$. For $k=0$ there is at least a factor $\sigma$ in front of $\nabla^mu\in\cE_1^++\cE_0$. For $k\ge1$ we have $\partial^{m-k}u\in\cE_{1-k}=\sigma^{k-1}\cE_0$, and there remains a factor $\sigma^{m-2}$, or $\sigma^\alpha$ if $m=2$. In particular $\norm e\le C\norm w$, and the coefficient of $\widetilde W$ in $e$ is $O(\sigma)$ if $m\ge3$ and $O(\sigma^\alpha)$ if $m=2$. So, in the products with the principal part $\Theta$ of $D^m_{\tilde g}u$, the terms of $e$ are estimated as $R$ and $\beta W$ in Step~2 of the proof of Theorem~\ref{t:poli}. The products with the other terms of \eqref{decomp}, that are bounded in $L^2(\Omega)$ by $C\norm w$, are $O(\norm w^2)$. Finally, in $a(u,u)$ the volume element and the norm of $D^mu$ are those of $g$, and in $\tilde a(u,u)$ those of $\tilde g$. Since $g-\tilde g=O(\sigma)$, this gives an additional error bounded by $C\int_\Omega\sigma\abs{D^m_{\tilde g}u}^2$, that is $O(\norm w^2)$ by \eqref{decomp}, \eqref{prod} and Lemma~\ref{l:Wi}(i). Then $a(u,u)=\tilde a(u,u)+O(\norm w^2)$.

\emph{Step 4: $u$ is almost optimal for $g$.} Let $\varphi\in C^\infty_c(\Omega)$. The difference $a(u,\varphi)-\tilde a(u,\varphi)$ contains the integral of $e\cdot D^m\varphi$, that is bounded by $C\norm w\norm\varphi_{H^m(\Omega)}$, and terms that are bounded by
\[
\int_\Omega\abs{D^m_{\tilde g}u}\,\sigma^{m-1-k}\abs{\partial^{m-k}\varphi}\le C\norm{\sigma D^m_{\tilde g}u}\,\norm{\sigma^{-k}\partial^{m-k}\varphi}\le C\norm w\,\norm\varphi_{H^m(\Omega)},
\]
by Hardy's inequality. The case $m=2$ is similar. Since $\abs{\tilde a(u,\varphi)}\le C\norm w\norm\varphi_{H^m(\Omega)}$ by Step~1, the same bound holds for $a(u,\varphi)$. Finally, \eqref{garding} holds for $g$, because the coefficients of $D^m_g$ are bounded and those of the principal part are continuous. So $q_m(w)=a(u,u)+O(\norm w^2)=m\DN(w)+O(\norm w^2)$, and the consequences for the eigenvalues follow as before.\qed

\subsection{The logarithm is optimal}
Let now $m=2$ and assume \eqref{A}. We take $\sigma$ as in Lemma~\ref{l:rho}. By Proposition~\ref{p:near2}, \eqref{expand} and \eqref{w2}, for every $w\in H^{1/2}(\Gamma)$ and $W=Pw$ we have
\begin{equation}\label{critical}
q(w)=2\DN(w)+4\int_\Omega\Delta\sigma\,W\,\partial W+O(\norm w^2).
\end{equation}
Let us see that the integral can be of the order of $\norm w^2\,\ell(w)^{1/2}$, and so the power of the logarithm in \eqref{main} cannot be improved. We consider $\Omega=\Sp^1\times(0,1)$ contained in $\Sp^1\times(-1,2)$, where $\Sp^1=\R/2\pi\mathbb Z$. Let $0\le\vartheta\in C^\infty_c(1,2)$, $\vartheta\not\equiv0$, let $k_0\ge1$ be an integer, and for $0<\eps\le1$ let
\[
g=dt^2+e^{2\psi}dx^2,\qquad\psi(x,t)=\eps\sum_{k\ge k_0}2^{-k}\,\vartheta(2^kt)\cos(2^kx)\ \text{ for }t>0,\qquad\psi=0\ \text{ for }t\le0 .
\]
The terms of this sum have disjoint supports and bounded gradients. So $g$ is Lipschitz, and it is smooth in $\Omega$. Near $\{t=0\}$ we take $\sigma=t$, and then $\Delta\sigma=\partial_t\psi=\eps h$, with $h=\sum_k\vartheta'(2^kt)\cos(2^kx)$. Let
\[
w_N=1+N^{-1/2}\sum_{k=k_0+1}^{k_0+N}\cos(2^kx)\ \text{ on }\{t=0\},\qquad w_N=0\ \text{ on }\{t=1\}.
\]
We have $\norm{w_N}^2=3\pi$, and $\ell(w_N)$ is comparable with $N$.

Let $W_0$ be the harmonic extension of $w_N$ for the flat metric, and let $Z=W-W_0$. Since $Z$ vanishes on $\Gamma$ and both metrics differ by $O(t)$ near $\{t=0\}$, we have $\norm{\nabla Z}\le C\norm{t\nabla W_0}\le C$, and by Hardy's inequality $\norm{Z/t}\le C$. So, if we replace $W$ by $W_0$ and the volume element of $g$ by $dx\,dt$ in the integral in \eqref{critical}, the error is $O(1)$. In the integral of $h\,W_0\,\partial_tW_0$, the main term is given by the product of the constant mode and each one of the other modes, and it is
\[
N^{-1/2}\sum_k\int_0^\infty\!\!\int_0^{2\pi}\vartheta'(2^kt)\cos^2(2^kx)\,(-2^k)\,e^{-2^kt}\,dx\,dt+O(1)=-\pi N^{1/2}\int_0^\infty\vartheta(z)e^{-z}\,dz+O(1).
\]
The product of two modes $2^i$ and $2^j$ interacts with $\cos(2^kx)$ only if $2^k=\abs{2^i\pm2^j}$. There are $O(N)$ of these triples, and each one contributes with $O(N^{-1})$. Therefore, by \eqref{critical},
\[
q(w_N)-2\DN(w_N)=-4\pi\eps\,N^{1/2}\int_0^\infty\vartheta(z)e^{-z}\,dz+O(1),
\]
and so \eqref{main} is optimal.

If we replace $\eps$ in the definition of $\psi$ by coefficients $\eps_k\to0$ with $\sum\eps_k^2=\infty$, then $g$ is of class $C^1$. Taking the coefficients of $w_N$ proportional to $\eps_k$, the same computation shows that $\abs{q(w_N)-2\DN(w_N)}/\norm{w_N}^2$ grows at least as $\bigl(\sum_{k\le k_0+N}\eps_k^2\bigr)^{1/2}$, and so it is not bounded. Hence \eqref{poli} is not true for every metric of class $C^1$.

Observe that these examples do not give information on the eigenvalues, since the functions $w_N$ combine very different frequencies.

\section{An interior statement for the bilaplacian}\label{sec:interior}

For $m=2$ the argument has a formulation that does not involve traces or Sobolev spaces.

\begin{theorem}\label{t:interior}
Let $\Omega\subset\R^n$ be a bounded open set, and let $\sigma\in C^\infty(\Omega)$ and $K>0$ be such that in $\Omega$
\begin{equation}\label{def}
0<\sigma\le K,\qquad\abs{\nabla\sigma}^2\le K,\qquad\abs{\partial_{ij}\sigma}\le K,\qquad\bigl|\abs{\nabla\sigma}^2-1\bigr|\le K\sigma ,
\end{equation}
and such that $\{\sigma\ge\eps\}$ is compact for every $\eps>0$. Let $W$ be harmonic in $\Omega$ with $W,\nabla W\in L^2(\Omega)$, and let
\[
N(W)=\int_\Omega W^2+\int_\Omega\sigma\abs{\nabla W}^2,\qquad
Q(W)=\inf\Bigl\{\int_\Omega\abs{\Delta(\sigma W+\varphi)}^2:\ \varphi\in C^\infty_c(\Omega)\Bigr\}.
\]
Assume that
\begin{equation}\label{carl}
\int_\Omega\sigma\,\abs{\nabla\Delta\sigma}^2\,W^2\le L\,N(W).
\end{equation}
Then $\bigl|Q(W)-2\int_\Omega\abs{\nabla W}^2\bigr|\le C\,N(W)$, with $C$ depending only on $n$, $K$, $L$ and the diameter of $\Omega$.
\end{theorem}
\begin{proof}
Let $u=\sigma W$ and $h=\Delta\sigma$, so that $\Delta u=2\partial W+hW$.

\emph{Step 1: $u$ is almost optimal.} Let $\varphi\in C^\infty_c(\Omega)$. Identity \eqref{claim} holds, with the same proof. By \eqref{def} we have Hardy's inequality $\int\sigma^{-2}\abs{\nabla\varphi}^2\le C\int\abs{D^2\varphi}^2=C\int(\Delta\varphi)^2$. Moreover $\int\sigma^2\abs{\nabla W}^2\le K\,N(W)$. Hence, as in Proposition~\ref{p:near2}, $\abs{\int\Delta u\,\Delta\varphi}\le C\,N(W)^{1/2}\norm{\Delta\varphi}$, and then $\int\abs{\Delta(u+\varphi)}^2\ge\int\abs{\Delta u}^2-C\,N(W)$. Therefore $0\le\int\abs{\Delta u}^2-Q(W)\le C\,N(W)$.

\emph{Step 2: two identities.} We have \eqref{id} and
\begin{equation}\label{cross2}
\int_\Omega h\,W\,\partial W=-\int_\Omega\sigma\bigl(W\,\nabla h\cdot\nabla W+h\,\abs{\nabla W}^2\bigr).
\end{equation}
They are the integrals of the divergences of $\sigma\bigl(\abs{\nabla W}^2\nabla\sigma-2\,\partial W\,\nabla W\bigr)$ and of $\sigma\,h\,W\,\nabla W$. There are no boundary terms, as one sees multiplying the fields by $\theta(\sigma/\eps)$, as in Section~\ref{sec:poli}. By \eqref{def} and \eqref{id}, $\bigl|\int\abs{\nabla W}^2-2\int(\partial W)^2\bigr|\le C\,N(W)$. By \eqref{carl} and \eqref{cross2}, $\bigl|\int h\,W\,\partial W\bigr|\le C\,N(W)$. Notice that \eqref{cross2} is the case $i=1$ of Lemma~\ref{l:cross}.

\emph{Step 3: conclusion.} Expanding the square, as in \eqref{expand},
\[
\int_\Omega\abs{\Delta u}^2=4\int_\Omega(\partial W)^2+4\int_\Omega h\,W\,\partial W+\int_\Omega h^2W^2=2\int_\Omega\abs{\nabla W}^2+O(N(W)).\qedhere
\]
\end{proof}

If the third derivatives of $\sigma$ are bounded, \eqref{carl} is trivial. This is the case, for instance, of $\sigma=\frac12(1-\abs x^2)$ in the unit ball. For domains of $\R^n$ with $C^{1,1}$ boundary, Theorem~\ref{t:interior} gives another proof of \eqref{poli} for $m=2$. In fact, the function of Lemma~\ref{l:sigma} satisfies \eqref{def}. If $W=Pw$, then $N(W)\le C\norm w^2$ by \eqref{Pbound} and \eqref{w1}, and the left-hand side of \eqref{carl} is bounded by $C\norm w^2$ by Lemma~\ref{l:Wi}(iii), which is enough for the proof. Finally, the functions that are admissible in \eqref{q} are those of $\sigma Pw+H^2_0(\Omega)$, and so $Q(Pw)=q(w)$.


\begin{thebibliography}{99}
\bibitem{Ag} M. S. Agranovich, \emph{On a mixed Poincar\'e--Steklov type spectral problem in a Lipschitz domain}, Russ. J. Math. Phys. \textbf{13} (2006), 239--244.
\bibitem{BS80} M. Sh. Birman and M. Z. Solomyak, \emph{Quantitative analysis in Sobolev imbedding theorems and applications to spectral theory}, Amer. Math. Soc. Transl. (2) \textbf{114}, 1980.
\bibitem{BS82} M. Sh. Birman and M. Z. Solomyak, \emph{Asymptotic behavior of the spectrum of variational problems on the solutions of elliptic systems}, Zap. Nauchn. Sem. LOMI \textbf{115} (1982), 23--39; English transl., J. Soviet Math. \textbf{28} (1985), 633--644.
\bibitem{BFG} D. Bucur, A. Ferrero and F. Gazzola, \emph{On the first eigenvalue of a fourth order Steklov problem}, Calc. Var. Partial Differential Equations \textbf{35} (2009), 103--131.
\bibitem{CS} L. Caffarelli and L. Silvestre, \emph{An extension problem related to the fractional Laplacian}, Comm. Partial Differential Equations \textbf{32} (2007), 1245--1260.
\bibitem{Ca1} J. S. Case, \emph{Boundary operators associated with the Paneitz operator}, Indiana Univ. Math. J. \textbf{67} (2018), 293--327.
\bibitem{Ca2} J. S. Case, \emph{Sharp weighted Sobolev trace inequalities and fractional powers of the Laplacian}, J. Funct. Anal. \textbf{279} (2020), 108567.
\bibitem{CG} S.-Y. A. Chang and M. d. M. Gonz\'alez, \emph{Fractional Laplacian in conformal geometry}, Adv. Math. \textbf{226} (2011), 1410--1432.
\bibitem{Dahl} B. E. J. Dahlberg, \emph{Estimates of harmonic measure}, Arch. Rational Mech. Anal. \textbf{65} (1977), 275--288.
\bibitem{Dahl2} B. E. J. Dahlberg, \emph{On the Poisson integral for Lipschitz and $C^1$-domains}, Studia Math. \textbf{66} (1979), 13--24.
\bibitem{Da} E. B. Davies, \emph{Heat kernels and spectral theory}, Cambridge Univ. Press, 1989.
\bibitem{FKS} E. B. Fabes, C. E. Kenig and R. P. Serapioni, \emph{The local regularity of solutions of degenerate elliptic equations}, Comm. Partial Differential Equations \textbf{7} (1982), 77--116.
\bibitem{FL} F. Ferraresso and P. D. Lamberti, \emph{Steklov vs. Steklov: a fourth-order affair related to the Babu\v{s}ka paradox}, Nonlinear Anal. Real World Appl. \textbf{87} (2026), 104464.
\bibitem{FGW} A. Ferrero, F. Gazzola and T. Weth, \emph{On a fourth order Steklov eigenvalue problem}, Analysis \textbf{25} (2005), 315--332.
\bibitem{Fi} G. Fichera, \emph{Su un principio di dualit\`a per talune formole di maggiorazione relative alle equazioni differenziali}, Atti Accad. Naz. Lincei Rend. Cl. Sci. Fis. Mat. Nat. (8) \textbf{19} (1955), 411--418.
\bibitem{GPPS} A. Girouard, L. Parnovski, I. Polterovich and D. A. Sher, \emph{The Steklov spectrum of surfaces: asymptotics and invariants}, Math. Proc. Cambridge Philos. Soc. \textbf{157} (2014), 379--389.
\bibitem{Gr} P. Grisvard, \emph{Elliptic problems in nonsmooth domains}, Pitman, 1985.
\bibitem{GW} M. Gr\"uter and K.-O. Widman, \emph{The Green function for uniformly elliptic equations}, Manuscripta Math. \textbf{37} (1982), 303--342.
\bibitem{Hi} M. W. Hirsch, \emph{Differential topology}, Springer, 1976.
\bibitem{Ho} L. H\"ormander, \emph{The spectral function of an elliptic operator}, Acta Math. \textbf{121} (1968), 193--218.
\bibitem{KLP} M. Karpukhin, J. Lagac\'e and I. Polterovich, \emph{Weyl's law for the Steklov problem on surfaces with rough boundary}, Arch. Ration. Mech. Anal. \textbf{247} (2023), Paper No. 77.
\bibitem{Ko} A. N. Kozhevnikov, \emph{Spectral problems for pseudodifferential systems elliptic in the Douglis--Nirenberg sense, and their applications}, Mat. Sb. \textbf{92(134)} (1973), 60--88; English transl., Math. USSR-Sb. \textbf{21} (1973), 63--90.
\bibitem{KS} J. R. Kuttler and V. G. Sigillito, \emph{Inequalities for membrane and Stekloff eigenvalues}, J. Math. Anal. Appl. \textbf{23} (1968), 148--160.
\bibitem{LP} P. D. Lamberti and L. Provenzano, \emph{On trace theorems for Sobolev spaces}, Matematiche (Catania) \textbf{75} (2020), 137--165.
\bibitem{LP2} P. D. Lamberti and L. Provenzano, \emph{On the explicit representation of the trace space $H^{3/2}$ and of the solutions to biharmonic Dirichlet problems on Lipschitz domains via multi-parameter Steklov problems}, Rev. Mat. Complut. \textbf{35} (2022), 53--88.
\bibitem{Liu11} G. Liu, \emph{The Weyl-type asymptotic formula for biharmonic Steklov eigenvalues on Riemannian manifolds}, Adv. Math. \textbf{228} (2011), 2162--2217.
\bibitem{Liu12} G. Liu, \emph{On asymptotic properties of biharmonic Steklov eigenvalues}, J. Differential Equations \textbf{261} (2016), 4729--4757.
\bibitem{Li} G. Liu, \emph{Spectral invariants of the perturbed polyharmonic Steklov problem}, Calc. Var. Partial Differential Equations \textbf{61} (2022), Paper No. 125.
\bibitem{McL} W. McLean, \emph{Strongly elliptic systems and boundary integral equations}, Cambridge Univ. Press, 2000.
\bibitem{Ne} A. Nekvinda, \emph{Characterization of traces of the weighted Sobolev space $W^{1,p}(\Omega,d_M^\varepsilon)$ on $M$}, Czechoslovak Math. J. \textbf{43} (1993), 695--711.
\bibitem{PS} L. Provenzano and J. Stubbe, \emph{Weyl-type bounds for Steklov eigenvalues}, J. Spectr. Theory \textbf{9} (2019), 349--377.
\bibitem{Ro} G. Rozenblum, \emph{Weyl asymptotics for Poincar\'e--Steklov eigenvalues in a domain with Lipschitz boundary}, J. Spectr. Theory \textbf{13} (2023), 755--803.
\bibitem{Sa} L. Sandgren, \emph{A vibration problem}, Medd. Lunds Univ. Mat. Sem. \textbf{13} (1955), 1--84.
\bibitem{St} E. M. Stein, \emph{Harmonic analysis: real-variable methods, orthogonality, and oscillatory integrals}, Princeton Univ. Press, 1993.
\bibitem{Xi} C. Xiong, \emph{Comparison of Steklov eigenvalues on a domain and Laplacian eigenvalues on its boundary in Riemannian manifolds}, J. Funct. Anal. \textbf{275} (2018), 3245--3258.
\bibitem{Ya} R. Yang, \emph{On higher order extensions for the fractional Laplacian}, arXiv:1302.4413.
\end{thebibliography}
\end{document}